\documentclass[12pt,leqno]{amsart}

\usepackage{amsmath}
\usepackage{amssymb}
\usepackage{amsthm} 
\usepackage[pagebackref]{hyperref} 
\hypersetup{
	colorlinks=true, %
	linkcolor=blue,  %
	citecolor=blue, %
}
\usepackage{esint} 
\usepackage{enumerate} 
\usepackage[shortlabels]{enumitem}
\usepackage{mathtools}
\usepackage{comment} 
\usepackage[english]{babel}
\usepackage[dvipsnames]{xcolor}
\usepackage{mathtools}

\usepackage[a4paper, margin={3cm}]{geometry}

\usepackage{tikz}
\usetikzlibrary{arrows.meta}

\numberwithin{equation}{section}

\newtheorem{lemma}{Lemma}[section]

\newtheorem{prop}[lemma]{Proposition}
\newtheorem{thm}[lemma]{Theorem}
\newtheorem{cor}[lemma]{Corollary}
\theoremstyle{definition}
\newtheorem{rmk}[lemma]{\bf Remark}
\newtheorem{defn}[lemma]{\bf Definition}

\newcommand{\N}{\mathbb{N}}

\newcommand{\R}{\mathbb{R}}

\renewcommand{\S}{\mathbb{S}}
\newcommand{\ra}{\rightarrow}
\newcommand{\da}{\downarrow}

\newcommand{\HD}{\mathcal{H}}
\newcommand{\norm}[1]{\left \lVert #1 \right \rVert}
\newcommand{\abs}[1]{\left \lvert #1 \right \rvert}

\DeclareMathOperator{\divv}{\mathrm{div}}

\DeclareMathOperator{\dist}{\mathrm{dist}}
\DeclareMathOperator{\Lip}{\mathrm{Lip}}
\renewcommand{\epsilon}{\varepsilon}
\renewcommand{\phi}{\varphi}

\newcommand{\ceil}[1]{\left \lceil #1 \right \rceil }

\allowdisplaybreaks

\title[Propagation of smallness in $C^1$ domains]{Sharp quantitative propagation of smallness from the boundary in $C^1$ domains}
\author{Yingying Cai}
\author{Cole Jeznach}
\author{Alberto Pacati}
\author{Carmelo Puliatti}
\address{YC, CJ, CP: Departament de Matem\`{a}tiques, Universitat Aut\`{o}noma de Barcelona, Bellaterra, 08193, Spain}
\email{yingying.cai@uab.cat}
\email{colejeffrey.jeznach@uab.cat}
\email{carmelo.puliatti@uab.cat}
\address{AP: Department of Mathematics, R\"amistrasse 101, ETH Z\"urich, 8092 Z\"urich, Switzerland.}
\email{alberto.pacati@math.ethz.ch}
\date{\today}
\addtocontents{toc}{\protect\setcounter{tocdepth}{1}}

\begin{document}

\begin{abstract}
    Let $\Omega\subset \mathbb R^n$ be a $C^1$ domain. We prove that, if $B(x,r)$ is an open ball centered at $\partial \Omega$, and $u$ a harmonic function in $\Omega\cap B(x,r)$ which vanishes continuously on $\partial \Omega\cap B(x,r)$, then a quantitative smallness condition on $\partial_\nu u$ at $\partial \Omega\cap B(x,r)$, formulated in terms of the $(n-1)$-dimensional Hausdorff measure, implies a suitable smallness of $|u|$ on $B(x,r/2)\cap \Omega$.
    This result also holds for Lipschitz domains with small local Lipschitz constant, it is the quantitative counterpart of a boundary unique continuation theorem for harmonic functions by Xavier Tolsa, and it is proved by a reduction to analogue estimates for signed solutions. Both the dimensionality $(n-1)$ of the boundary smallness condition and the H\"older-type dependence of our estimate on the smallness parameter are sharp.
\end{abstract}
	
\maketitle

\tableofcontents

\section{Introduction}

The topic of unique continuation for elliptic equations is an old one, dating back at least to the work of Carleman on elliptic systems in the plane. Roughly speaking, unique continuation results for a PDE (or a PDE in a domain) give a measure of how much information is needed about a solution to determine its values uniquely everywhere. For example, if $u$ is harmonic in the open ball $B_1\coloneqq B(1,0) \subset \R^n$, then $u$ is analytic, and so the values of $u|_{B_r}$ for $0 < r < 1$ determine $u$ uniquely in $B_1$. Equivalently, harmonic functions satisfy the weak unique continuation principle: any harmonic function $u$ defined in a connected domain $\Omega$ which vanishes on a non-trivial open subset $U \subset \Omega$ vanishes identically in $\Omega$.

Typically one uses one of two tools in elliptic unique continuation: Carleman estimates or monotonicity formulas. The former refer to weighted integral estimates for differential operators, first introduced by Carleman in \cite{C39}, which have been adapted to many contexts to prove quantitative uniqueness properties of solutions. For example, we know from the Carleman estimates proved in works \cite{JK85, Wolff92, KT01} that if $u \ne 0 $ solves
\begin{align*}
	-\Delta u + W \cdot \nabla u + V u = 0 \text{ in } B_2 \subset \R^n
\end{align*}
with $V \in L^{n/2}(B_2)$ and $W \in L^p(B_2)$ for $p > n$, then $u$ cannot vanish to infinite order at the origin, and moreover, these thresholds of integrability of $W$ and $V$ are sharp. Such solutions also satisfy a \textit{propagation of smallness property}: if $u$ solves the above and is normalized so that $\sup_{B_{2}} \abs{u} = 1$, then 
\begin{align*}
	\HD^{n} \left(  \{x \in B_{1} \; : \;   \abs{u(x)} \le \epsilon   \}  \right) \ge \gamma \Rightarrow \sup_{x \in B_{1}} \abs{u(x)} \le \frac{C}{\log(1/\epsilon)^c}
\end{align*}
where $C > 1$ and $c \in (0,1)$ depend on $n$, $\gamma$, $W$ and $V$, but not on $u$ or the small parameter $\epsilon \in (0,1)$ \cite{MV12}.

The techniques of this paper are focused on the latter category: monotonicity formulas.  Garofalo and Lin showed \cite{GL86} that if $u$ solves the elliptic equation 
\begin{align}\label{eqn:elliptic_pde}
	-\divv(A \nabla u ) = 0 \text{ in } B_2 \subset \R^n
\end{align}
where $A$ is symmetric, uniformly elliptic, and Lipschitz, then the \textit{Almgren frequency function} (appropriately normalized)
\begin{align}\label{eqn:frequency_intro}
	N_u(0,r) \coloneqq \frac{r  \int_{B_r} A \nabla u \cdot \nabla u  \; dx }{  \int_{\partial B_r} u^2 \mu_A   \; d\sigma }
\end{align}
satisfies the almost-monotonicity property $\tfrac{d}{dr} \log(N_u(0,r)) \ge -C$. The quantity \eqref{eqn:frequency_intro} is in some sense an average homogeneity of $u$ inside $B_r$, and so the almost-monotonicity (and hence boundedness) properties of $N_u(0,r)$ can be used to also show that any non-trivial solution $u$ of \eqref{eqn:elliptic_pde} cannot vanish to infinite order at the origin. The influential techniques introduced by Naber-Valtorta \cite{NV17} and Logunov-Malinnikova \cite{LM-notes, LM-notes2} have led to a resurgence in interest in quantitative unique continuation properties for solutions of \eqref{eqn:elliptic_pde} using such monotonicity formulas. For example, we know that non-trivial solutions of \eqref{eqn:elliptic_pde} have critical set 
\begin{align*}
	\mathcal{C}(u) \coloneqq \{  x \in B_{1} \; : \; \abs{\nabla u (x)} = 0  \}
\end{align*}
which is finitely $(n-2)$-rectifiable and satisfies $(n-2)$-dimensional Minkowski estimates in terms of $N_u(0,2)$ \cite{NV17}. Moreover, one has a propagation of smallness result for the gradient, in the sense that if $u$ is non-trivial and solves \eqref{eqn:elliptic_pde}, then for sufficiently small $\delta > 0$ and compact subsets $ F \subset B_1$ so that $\HD^{n-1-\delta}(F) \ge \gamma$, one has the estimate
\begin{align*}
\sup_{B_1} \abs{\nabla u} \le C \left( \sup_{F} \abs{\nabla u }  \right)^{\alpha} \left( \sup_{B_2} \abs{\nabla u} \right)^{1-\alpha }
\end{align*}
for some $C > 1$ and $\alpha \in (0,1)$ depending on $A$, $n$, $\delta$, and $\gamma$ \cite{LM-notes}. Such an estimate for arbitrary $\delta \in (0,1)$ was only recently proved for harmonic functions in \cite{FG-preprint}, and for solutions with $A$ Lipschitz by the second author in \cite{Jeznach-preprint}.

\vspace{0.5em}

Such frequency functions have also proved useful in the study of unique continuation properties for harmonic functions (or Laplace eigenfunctions) at the boundary. Consider the setting of a domain $\Omega \subset \R^n$ such that $0 \in \partial \Omega$, and a harmonic $u \not \equiv 0 $ with locally zero Dirichlet data:
\begin{align}\label{eqn:elliptic_bdry_intro}
	\begin{split}
		-\Delta u & = 0 \text{ in } B_2 \cap \Omega, \\
		u & = 0 \text{ on } B_2 \cap \partial \Omega.
	\end{split}		
\end{align}
When $\partial \Omega$ is $C^{1,\mathrm{Dini}}$ (convex resp.), we know that solutions $u$ cannot vanish to infinite order at any $x \in \partial \Omega \cap B_2$ \cite{AE97} (\cite{AEK95} resp.). We also know that the boundary critical set $\mathcal{C}(u) \cap \partial \Omega $ is finitely $(n-2)$ rectifiable and satisfies $(n-2)$-dimensional Minkowski estimates \cite{KZ22} (resp., has dimension $(n-2)$ \cite{Mccurdy23}). All of these results rely on some form of the Almgren frequency function as in \eqref{eqn:frequency_intro} being almost-monotone, and thus bounded. It is also worth mentioning that the openness condition on the zero Dirichlet data of $u$ is necessary, even in the upper half space \cite{BW90}. 

One of the most recent advances in this area is the work of Tolsa \cite{Tolsa23}, who showed that when $\Omega$ is a Lipschitz domain with small enough Lipschitz constant, any such non-trivial solution $u$ of \eqref{eqn:elliptic_bdry_intro} must satisfy 
\begin{align}\label{eqn:intro_zero_m}
	\HD^{n-1} \left(  \{ x \in \partial \Omega \cap B_2 \; : \; \partial_\nu u (x) = 0  \}  \right) = 0,
\end{align}
where $\partial_\nu u$ denotes the normal derivative of $u$.
In this context, $u$ is regular enough up to the boundary to conclude $\partial_\nu u \in L_{\mathrm{loc}}^2(\partial \Omega \cap B_2)$, and so a statement about almost-everywhere vanishing is well-defined (though, see also the work of \cite{Gallegos} where the author shows that there is a notion of boundary critical set which is well-defined pointwise everywhere, and has dimension \textit{strictly} less than $(n-1)$). The same conclusion for Lipschitz domains with (large) constant remains open. The purpose of this article is to provide a sharp propagation of smallness result associated to a quantification of the qualitative property \eqref{eqn:intro_zero_m}:

\begin{thm}\label{thm:main_intro}
	There is a small dimensional constant $\tau_0(n) >0$ so that the following holds. Let $\Omega\subset \mathbb R^n$ be a Lipschitz domain with constant $0 < \tau < \tau_0(n)$, let $x \in \partial \Omega$ and $ 0 < r < \mathrm{diam} (\Omega)$, and suppose that $u \in C( \overline{ \Omega \cap B(x,r)}  ) $ solves
	\begin{align*}
		\left \{  \begin{array}{rl} 
			\Delta u  = 0 & \text{ in } \Omega \cap B(x,r), \\
			u = 0 & \text{ on } \partial \Omega \cap B(x,r),
		\end{array}   \right. \qquad \sup_{ B(x,r) \cap \Omega } \abs{u} = 1. 
	\end{align*}
	Then for $\epsilon \in (0,1)$, 
	\begin{align*}
		\HD^{n-1} \left(   \{  y \in \partial \Omega \cap B(x,r) \; : \; r \abs{\partial_\nu  u(y)} \le \epsilon  \}  \right) \ge \, \gamma r^{n-1}
	\end{align*}
	for some $\gamma  > 0$ implies that
	\begin{align*}
		\sup_{ B(x,r/2) \cap \Omega   } \abs{u} \le C \epsilon^{\alpha}
	\end{align*}
	where $C >1$ and $\alpha  \in (0,1)$ depend just on the dimension and $\gamma$.
\end{thm}

The $(n-1)$-dimensionality of the set $F$ is the correct one, since one can construct a $C^1$ domain and an associated non-trivial and non-negative harmonic function for which $\partial_\nu u$ vanishes on a subset $F$ of dimension $(n-1)$ with $\mathcal{H}^{n-1}(F)=0$. See Proposition \ref{prop:eg}, which is inspired by the example in \cite{Gallegos}. One may think that this example exploits the fact that the optimal regularity for $\partial_\nu u = \partial_\nu G$ for the Green's function $G$ in a $C^1$ domain $\Omega$ is that $\log(\partial_\nu G) \in \mathrm{VMO}$ (but in general, $\log(\partial_\nu G)$ need not be continuous or bounded) \cite{JK82}.

Also, the quantitative dependence $\epsilon^\alpha$ as in Theorem \ref{thm:main_intro} was proved, in the interior case, in \cite{Nad79} for solutions to elliptic equations with analytic coefficients. Even in the interior this dependence is sharp: it can be seen by considering, for example, the harmonic function $u(x,y) = \mathrm{Re}((x+iy)^k)$ in the plane. For a more detailed account on the motivation and history of quantitative unique continuation, we refer to the ICM proceeding \cite{LM-notes}. The interested reader can also find a more extensive discussion of classical and latest works on interior and boundary unique continuation in the recent expository article \cite{KZ26}.

\subsection*{Discussion of the main result}

Notice that by taking $\epsilon = 0$ in Theorem \ref{thm:main_intro}, one obtains the main result of \cite{Tolsa23} as a consequence. However, we emphasize that Theorem \ref{thm:main_intro} is not merely a quantification of Tolsa's work, nor can such a result be obtained by compactness methods. While the tools used are similar to those in \cite{Tolsa23} and \cite{LMNN}, we actually deduce Theorem \ref{thm:main_intro} by providing a reduction to \textit{signed} solutions, and this reduction could prove useful outside the context of this paper. For signed solutions, Theorem \ref{thm:main_intro} is almost an immediate consequence of the $A_\infty$ property for harmonic measure in Lipschitz domains by Dahlberg's Theorem \cite{Dah77}. In particular, it also holds in Lipschitz domains with large constant (and even in much more generality). 

The key idea in \cite{LMNN, Tolsa23} and the current paper is to study the size and structure of the level sets of the doubling index $N$ associated to $u$, which is simply an integrated version of the Almgren frequency function:
\begin{align*}
	N_u(x,r) \coloneqq  \log \left( \frac{ \int_{\Omega \cap B(x,2r)} u^2   }{ \int_{\Omega \cap B(x,r)} u^2 }  \right).
\end{align*}
In Lipschitz domains with small enough Lipschitz constant, one always has a very good doubling inequality,
\begin{align*}
	N_u(x,r) \le (1 + \epsilon) N_u(x,2r), \; \; x \in \partial \Omega. 
\end{align*}
Coupled with the fact that this doubling index must decrease on a definitive portion of the boundary, one concludes (loosely speaking) that the average of $N_u(x,r)$ is decreasing geometrically in the sense that 
\begin{align*}
	\int_{ \partial \Omega \cap B_1  } N_u(x, r/A) \; d\sigma(x) \le (1 -a) \int_{ \partial \Omega \cap B_1 } N_u(x, r) \; d\sigma(x),
\end{align*}
for some $a \in (0,1)$ and $A \gg 1$. Leveraging this fact, our main reduction says that for \textit{any} measurable $F \subset \partial \Omega \cap B_{1/2}$ with $\HD^{n-1}(F) \ge \gamma$, one can find a sequence of decreasing balls $B_{1/2}(x_0) \supset B_{1/4}(x_0) \supset \cdots \supset B_{2^{-k}}(x_0)$ centered on $\partial \Omega$ so that $u$ is signed in $B_{2^{-k}}(x_0) \cap \Omega$ and $\HD^{n-1}(F \cap B_{2^{-k}}(x_0)  ) \ge (\gamma /4)\HD^{n-1}(B_{2^{-k}}(x_0)\cap\partial\Omega)$, and so that the length of the chain $k$, and the doubling index $N_u(x_0, 2^{-j})$ for $1 \le j \le k$ are quantitatively controlled in terms of a bound for $N_u$ at scale $1$. In particular, the result of \cite{Tolsa23} follows directly from such a statement and Dahlberg's theorem, since if \eqref{eqn:intro_zero_m} fails, then it must also fail for a non-negative solution. For a more rigorous statement, see Corollary \ref{cor:main_tool}.
Finally, we remark that while Theorem \ref{thm:main_intro} has not appeared in this form for more regular (e.g., $C^{1,\alpha}$) domains, it can be proved using the iterative inequality arguments of \cite{LM-notes} and the fact that $N_u(x,r)$ is bounded in domains with such strong regularity. In some sense, the arguments that can be applied there then look similar to the case for interior estimates to solutions to elliptic equations with Lipschitz coefficients. In our setting of Lipschitz domains with small constant, one of our main difficulties is that $N_u(x,r)$ is not even known to be bounded in $r$, and so a new technique is required to obtain a propagation of smallness type result as in Theorem \ref{thm:main_intro}.

\subsection*{Organization of the paper}

First, we define the maximal doubling index $N^*$ and prove some basic monotonicity properties associated to $N^*$ in Section \ref{sec:tools}. In Section \ref{sec:main}, we prove our main reduction result, Corollary \ref{cor:main_tool}, and show how this yields Theorem \ref{thm:main_intro}. See in particular Theorem \ref{thm:main}. In Section \ref{sec:eg}, we provide an example to show that one cannot take subsets $F$ of dimension $(n-1)$ in Theorem \ref{thm:main_intro}; see Proposition \ref{prop:eg}. Finally, the Appendix contains a frequency-pinching result for the so-called Kukavica-Nystr\"om frequency function, which was already known for the Almgren frequency in \cite{NV17}. For completeness, we provide the analogous proof here. 

\subsection*{Notation}
The entirety of this paper is valid in $\R^n$ for $n \ge 2$. We usually denote by $B(x,r)$ the Euclidean ball with radius $r > 0$ and center $x \in \R^n$, and when $x =0$ we often write $B_r = B(0,r)$. The constants $C > 1$ and $c \in(0,1)$ can vary line by line and will depend only on the dimension $n$.  

\subsection*{Acknowledgments}

The work on this article started at the GMTKonnevesi workshop, which was funded by the European Union (ERC 101087499 MUSING). Views and opinions expressed are however those of the author(s) only and do not necessarily reflect those of the European Union or European Research Council. Neither the European Union nor the granting authority can be held responsible for them. The authors want to thank Konneveden tutkimusasema for hosting them during this workshop.

Y.C. and C.J. were supported by MICIU (Spain) under the grant PID2024-160507NB-I00. C.J. was also supported by NSF-DMS-2503326. A.P. is partially supported by the Simons Collaboration on Localization of Waves (grant 563916, SM) and the Simons Initiative on Geometry of Flows.
C.P. was supported by the Ram\'on y Cajal fellowship grant RYC2023-045598-I (MICIU, Spain), and partially supported by the grants PID2023150984NB-I00 and PID2024-155320NB-I00 funded by MICIU/AEI/10.13039/501100011033/ FEDER, EU.

\subsection*{AI Disclosure}
LLMs or AI were not used in any part of this work/manuscript, other than generating the TikZ code of Figure \ref{fig:domain_Omega} from the authors' drawing.

\section{The main tools}\label{sec:tools}

First, let us introduce some notation, and basic lemmas. It shall be useful to adopt and modify the notation of \cite{LMNN}. Recall that a domain $\Omega \subset \R^n$ is a connected open subset of $\R^n$. 

\begin{defn}
	Let $\Omega \subset \R^n$ be a domain, $\tau \in (0,1)$, and $B = B(x,r)\subset \mathbb R^n$ be a ball with $x \in \partial \Omega$. Then we say that $\partial \Omega$ is $\tau$-Lipschitz in $B$ if there is an isometry $T: \R^n \ra \R^n$ and a $\tau$-Lipschitz function $\phi\colon \mathbb R^{n-1}\to \mathbb R$ so that $\phi(0) = 0$ and 
	\begin{align*}
		\Omega \cap B = T \left( \{ (y', y_n) \in B(0,r) \subset \R^n \; : \;  x_n > \phi(x') \}  \right).
	\end{align*} 
	In this case we write that $\partial \Omega \cap B \in \Lip(\tau)$. 
\end{defn}

In the rest of the section, we shall make the following two assumptions:
\begin{align}\label{cond:small_lip}
	x \in \partial \Omega, \; \partial \Omega \cap B(x,R) \in \Lip(\tau), 
\end{align}
\begin{equation}\label{cond:u_dirichlet}
	\begin{split}
		u  \in C(\overline{\Omega}), \qquad \left \{ \begin{array}{rl}
			-\Delta u  = 0 & \text{ in } \Omega, \\
			u  = 0 & \text{ on } \partial \Omega \cap B(x,R).
		\end{array} \right. 
	\end{split}
\end{equation}
In other words, \eqref{cond:small_lip} says that $\partial \Omega$ is $\tau$-Lipschitz in $B(x,R)$, while \eqref{cond:u_dirichlet} says $u$ is a harmonic function (continuous up to the boundary of $\Omega$) with locally zero Dirichlet boundary data in $B(x,R)$.

Next, we recall some crucial properties of the frequency function (and maximal frequency function) for $u$ and $\Omega$ satisfying \eqref{cond:small_lip}-\eqref{cond:u_dirichlet}. First, we define two versions of the doubling index for $u$:
\begin{defn}\label{def:N}
	Whenever $u \in C(\overline{\Omega})$ solves \eqref{cond:u_dirichlet} and is not identically zero, we set 
	\begin{align*}
		H_u(y,r) \coloneqq \int_{B(y,r) \cap \Omega} u^2, \qquad N_u(y,r) \coloneqq \frac{1}{(2 \log 2)} \log \frac{ (2r)^{-n} H_u(y,2r)  }{r^{-n}  H_u(y,r)}.
	\end{align*}
\end{defn}
The appearance of the factor $1/(2\log 2)$ above only plays a role
in the proof of Lemma \ref{lem:true_bdd}, where we want to
normalize $N_u(y,r)$ in such a way that $N_u(y,r)$ can only
``pinch'' around integer values, just like the usual Almgren
frequency function. See also Lemma \ref{lem:appendix}.
Notice also that, since the zero extension of $u^2$
is subharmonic in $B(x,R)$, the function $r\mapsto r^{-n}H_u(y,r)$
is nondecreasing on $(0,R/2)$ for every $y\in B(x,R/2)$.

\subsection{A standard construction of cubes covering $\partial \Omega$}

To define a version of the maximal doubling index, $N_u^*$, we need the following standard construction. Suppose that $\Omega \subset  \R^n$ and $B(x,R)$ are such that $x \in \partial \Omega$ and $\partial \Omega \cap B(x,R) \in \Lip(\tau)$ with $\tau \in (0, (16 \sqrt{n})^{-1})$. After changing variables by an isometry, we may assume that $\Omega$ is given by the region above the graph of a function $\phi: \R^{n-1} \ra \R$, with $\phi(x) = 0$ in the following coordinates:
\begin{align*}
	\Omega \cap B(x,R/2) = B(x, R/2) \cap \{ (y', y_n) \; : \; y_n > \phi(y)    \}.
\end{align*}
We can then construct a standard family of $(n-1)$-dimensional cubes whose ``lifts'' cover a good portion of the graph $\partial \Omega \cap B(x, R/2)$ in the following way. 

First, let $Q \subset \R^n$ be any cube of side-length $\ell(Q)$ with axis-parallel sides whose center $x_Q$ satisfies $x_Q \in \partial \Omega$, and for which $2AQ \subset B(x,R/64)$ where $A \ge 16$ will be a constant determined later. Any such cube $Q$ is called a \textit{standard cube centered on $\partial \Omega$}. Fix an integer $k \ge 3$, and consider the projection $\check{Q} \coloneqq \pi_{\R^{n-1}}(Q)$ of $Q$ onto the first $(n-1)$ coordinates. Since $\check{Q}$ is a cube in $\R^{n-1}$, we can divide $\check{Q}$ into $2^{k(n-1)}$ disjoint dyadic subcubes, $\check{q}_1, \dotsc, \check{q}_{2^{k(n-1)}} \subset \R^{n-1}$ of side-length $2^{-k}\ell(Q)$, and ``lift'' each such cube to a cube $q_1, \dotsc, q_{2^{k(n-1)}} \subset \R^{n}$ with axis-parallel sides, which is centered on $\partial \Omega$. More explicitly, if $\check{q}_i$ has center $x'_i\coloneqq x'_{\check{q}_i}\in \mathbb R^{n-1}$ and side-length $\ell = 2^{-k} \ell(Q) $, then $q_i$ is the cube in $\R^n$ with center $(x'_{i}, \phi(x'_{i}))$ and side-length $\ell$.
We introduce the notation 
\begin{align*}
	\mathcal{D}_k^{\partial \Omega}(Q) = \{ q_1, \dotsc, q_{2^{k(n-1)}}  \},
\end{align*}
to denote the new dyadic cubes with centers on $\partial \Omega \cap Q$. Notice that since $\partial \Omega \cap B(x,R) \in \Lip(\tau)$ with $\tau < (16\sqrt n)^{-1}$, we easily see that 
\begin{align*}
	\partial \Omega \cap Q = \partial \Omega \cap \left( \cup_{q \in \mathcal{D}_k^{\partial \Omega}(Q) } \partial \Omega \cap q \right),
\end{align*}
and moreover, that the $q \in \mathcal{D}_k^{\partial \Omega}(Q)$ are pair-wise disjoint standard  cubes centered on $\partial \Omega$. We also use the notation $\mathcal{D}_k(\pi(Q))$ to denote the collection of true $(n-1)$-dimensional dyadic cubes $\{\check{q}_1, \dotsc, \check{q}_{2^{k(n-1)}}\}$. 

In the following definition, one can think $A \ge 2$ is a large fixed constant (and in the future, all constants are allowed to depend on $A$). In the end, our choice of $A$ will only require $A \ge 16$ (see Theorem \ref{thm:main}) but for notational reasons, it is simpler to just keep the variable $A$. 
\begin{defn}\label{def:N_*}
	Let $Q \subset \R^{n}$ be any standard cube centered on $\partial \Omega$, and suppose that $\Omega$ and $u$ satisfy \eqref{cond:small_lip} and \eqref{cond:u_dirichlet}. Then we define 
	\begin{align*}
		N_u^*(Q) \coloneqq \sup \left \{N_u(x,r)  \; : \;  x \in Q \cap \partial \Omega, \; \;  A \ell(Q) \le r \le 2 A \ell(Q) \right \}
	\end{align*}
	to be the maximal doubling index of $u$ in $Q$. 
\end{defn}
The cautious reader will note that our definition of $N_u^*(Q)$ differs from that of \cite[Section 3.4]{LMNN}, since we only consider the doubling index for $x \in \partial \Omega$.
First, we remark some preliminaries of the quantity $N_u^*(Q)$. The minor difference in the definition highlighted above is not an obstruction and, since the proofs of the following lemmas go through as in \cite{LMNN}  almost unchanged, we refer the reader to this paper for the proofs of Lemmas \ref{lem:almost_monotonicity} to \ref{lem:N*_comp}. In particular, the following Lemma corresponds to \cite[Lemma 4]{LMNN}, written in our notation for convenience.

\begin{lemma}[Doubling of $N_u^*(Q)$]\label{lem:almost_monotonicity}
	For each $\epsilon > 0$ and $k \ge 1$, there exists some $\tau_{\epsilon, k} \in (0,1)$ depending just on $\epsilon$, $k$, and the dimension $n$ so that the following holds. 
	
	If $\Omega$ and $u$ satisfy \eqref{cond:small_lip} and \eqref{cond:u_dirichlet} with $\tau < \tau_{\epsilon, k}$, then for any standard cube $Q$ centered on $\partial \Omega$, and any $q \in \mathcal{D}_k^{\partial \Omega}(Q)$, we have that 
\begin{align}\label{eqn:almost_monotonicity}
		N_u^*(q) \le (1 + \epsilon) N_u^*(Q).
	\end{align}
	Moreover, whenever $x \in \partial \Omega \cap Q$ and $r < R/16$, then we have
	\begin{align}\label{eqn:almost_monotonicty_ptwise}
		N_u(x,r) \le (1+\epsilon) N_u(x,2r). 
	\end{align}
\end{lemma}

For the proof of the next lemma, we refer to \cite[Lemma 7]{LMNN}.
\begin{lemma}[Hyperplane lemma]\label{lem:hyperplane_lem}
	There exist $k_0 \ge 3$ and $N_0 \ge 1$ such that for any integer $k \ge k_0$ there exists $\tau_k \in (0,1)$ small enough so that the following holds.
	
	Suppose that $\Omega$ and $u$ are such that \eqref{cond:small_lip} and \eqref{cond:u_dirichlet} hold, and let $Q$ be a standard cube centered on $\partial \Omega$. Then if $N_u^*(Q) > N_0$, then there exists some $q \in \mathcal{D}_k^{\partial \Omega}(Q)$ for which $N_u^*(q) \le N_u^*(Q)/2$.  
\end{lemma}

We have the next hyperplane lemma, which says that all harmonic functions $u$ satisfying \eqref{cond:u_dirichlet} with bounded growth have a sizeable ball near the boundary where $u$ is non-vanishing in $\Omega$, as long as $\partial \Omega$ is flat enough. See also \cite[Lemma 8]{LMNN}.
\begin{lemma}[Second hyperplane lemma]\label{lem:hyperplane_lem_2}
	For each $N_0 \ge 1$, there exists an integer $k_0(N_0) \ge 3$ and $\tau_0(N_0) \in (0,1)$ small so that the following holds. 
		
	Let $\Omega$ and $u$ satisfy \eqref{cond:small_lip} and \eqref{cond:u_dirichlet} with $\tau < \tau_0$, and let $Q$ be a standard cube centered on $\partial \Omega$ with $N^*_u(Q) \le N_0$. Then for each $k \ge k_0$, there exists some $q \in \mathcal{D}_k^{\partial \Omega}(Q)$ for which $\{ u = 0\} \cap q \cap \Omega = \emptyset$, i.e., $u$ has a sign in $\Omega \cap q$.  
\end{lemma}
\begin{rmk}
    Notice that, in the statement of Lemma~\ref{lem:hyperplane_lem_2}, we are implicitly assuming that $\tau_0$ is chosen small enough (depending only on $n$) so that $\Omega\cap q$ is connected for any $q\in \mathcal{D}^{\partial\Omega}(Q)$. 
\end{rmk}

As is well known in the case in the interior, we also have comparability of the doubling index for points $x_i \in \partial \Omega$ which are close; see \cite[Corollary 1]{LMNN}.
\begin{lemma}\label{lem:N*_comp}
	There exists $\tau_0 \in (0,1)$ small so that whenever $\Omega$ and $u$ satisfy \eqref{cond:small_lip} and \eqref{cond:u_dirichlet} with $\tau < \tau_0$, and $x_i \in \partial \Omega \cap B(x,R/16)$ with $\abs{x_1 - x_2} < r/4 < R/64$, then 
	\begin{align*}
		N_u(x_1, r/2) \le 4 N_u(x_2, r).
	\end{align*}
\end{lemma}

We need one last useful tool, which does not seem to be written anywhere in the literature, and shall make the proof of our main result much simpler. Notice in the following that the subcubes $q \subset Q$ can be \textit{arbitrarily small}. This Lemma shall be particularly useful in showing that once one finds many nested cubes in which Lemma \ref{lem:hyperplane_lem} applies, the maximal doubling index will remain bounded. Its proof uses some properties of the Kukavica-Nystr\"om frequency function $N_u^{\mathrm{KN}}$, see Appendix \ref{sec:appendix}.

\begin{lemma}[True boundedness]\label{lem:true_bdd}
	For each $N_0 > 5/4$, there exists some $\tau_{0}(N_0) \in (0,1)$ small so that the following holds.
	
	Let $\Omega$ and $u$ satisfy \eqref{cond:small_lip}, \eqref{cond:u_dirichlet} with $\tau < \tau_{0}(N_0)$, and suppose that $Q$ is a standard cube centered on $\partial \Omega$. Then $N_u^*(Q) \le N_0$ implies that $N_u^*(q) \le 2 N_0$ for any $q \in \mathcal{D}_k^{\partial \Omega}(Q)$ and any $k \ge 3$. 
\end{lemma}
\begin{proof}
	First, we remark the following straightforward fact, which is easy to prove with a normal families argument: for each $\delta >0$, there exists $\tau_0$ so that if $x$, $R$, $\Omega$ and $u$ are as in \eqref{cond:small_lip} and \eqref{cond:u_dirichlet} with $\tau < \tau_0$, then for each $y \in B(x,R/16)$ and $0 < r < R/16$, there exists a function $v \in C(\overline{B(y,r) \cap \{(z',z_n) : z_n > y_n\} })$ which is harmonic in $B(y,r) \cap \{(z', z_n) : z_n > y_n \}$, vanishes continuously on the flat boundary $B(y,r) \cap \{z_n = y_n\}$, and is close to $u$ in the sense that 
    \begin{align}\label{eqn:approx}
		\int_{B(y,r)} \left(u - v\right)^2 \le \delta \int_{B(y,2r)} u^2.
	\end{align}
    Here we make the usual convention that in the integral above, $u$ and $v$ are extended by zero outside of their respective domains.

    Let $C>1$ be a (large) constant to be fixed later in the proof, independent on $N_0$.
	Let also $\delta=\delta(n, C, N_0)$ be chosen small enough so that 
	\begin{align*}
		C (\delta 2^{4n+10N_0})^{1/2} < 1/32,
	\end{align*}
	and assume that $\tau_0(N_0)$ is small enough so that \eqref{eqn:approx} holds and, moreover, Lemma \ref{lem:almost_monotonicity} applies with $\epsilon = 1/(64N_0)$ and $1\leq k \leq 4$.
	
	Suppose now that $Q$ is a standard cube centered on $\partial \Omega$, as in the statement of the lemma. We claim that for each $y \in Q \cap \partial \Omega$ and for each $ 0 < r  \le  A \ell (Q)$, we have 
    \begin{equation}\label{eq:claim_l28}
        N_u(y,r) \le \ceil{N_0}+1/2,
    \end{equation}
    which readily implies our desired conclusion. Clearly this bound holds for $y \in Q$ and $(A/16) \ell(Q) \le r \le A \ell(Q)$ since, for each such $y$ and $r$, by definition of maximal doubling index there exists some subcube $q \in \mathcal{D}_k^{\partial \Omega}(Q)$, $1 \le k \le 4$ for which $N_u(y,r) \le N_u^*(q)$, and then Lemma \ref{lem:almost_monotonicity} with the choice of $\varepsilon$ above gives that 
	\begin{align*}
		N_u(y,r) \le N_u^*(q) \le (1+ 1/(64N_0))N_0 = N_0 + 1/64 < \ceil{N_0}+1/2.
	\end{align*}
	Hence if the claim \eqref{eq:claim_l28} fails, there exists some $y \in Q$ and some radius $0<r_0 < (A/16)\ell(Q)$ so that $N_u(y,r_0) > \ceil{N_0}+1/2$, but for which we have $N_u(y, 2^{k}r_0) \le \ceil{N_0}+1/2$ for $1 \le k \le 4$. By the almost monotonicity of Lemma \ref{lem:almost_monotonicity}, we have also that
	\begin{align*}
		N_u(y, r_0) %
        \leq  (1 + 1/(64N_0)) (\ceil{N_0} + 1/2) \le \ceil{N_0} + 17/32, \\
		N_u(y, 2^kr_0) \ge \ceil{N_0} + 15/32, \; \; 1 \le k \le 4.
	\end{align*}
	
	Applying \eqref{eqn:approx}, we choose some function $v$, harmonic in $B(y, 16r_0) \cap \{(z', z_n): z_n > y_n \},$ so that 
	\begin{align*}
		\fint_{  B(y, 16 r_0)   }  (u-v)^2 \le \delta \fint_{   B(y, 32 r_0)   } u^2 \le \delta 2^{10 N_0} \fint_{  B(y,  r_0  )  } u^2 
	\end{align*} 
	where in the last inequality, we use the definition of $N_u(y,2^k r_0)$ and its bounds.

	This implies in particular that for $0 \le k \le 4$, we have 
	\begin{align*}
		\fint_{B(y, 2^k  r_0)} (u-v)^2 \le \delta 2^{4n + 10 N_0} \fint_{B(y, r_0)} u^2 \le \delta 2^{4n + 10 N_0} \fint_{B(y, 2^k r_0)} u^2.
	\end{align*}
	Hence, by the Cauchy-Schwarz inequality this allows us to estimate that, for $\tilde{\delta} = \delta 2^{4n + 10 N_0} \ll 1$,
	\begin{align*}
		\fint_{B(y, 2^k r_0)} v^2 \le \fint_{B(y, 2^k r_0)} u^2 + (u-v)^2 + 2 \abs{u} \abs{u-v}  \le (1 + 3 \tilde{\delta}^{1/2}  ) \fint_{B(y, 2^k  r_0)} u^2,
	\end{align*}
	Similarly, one sees that 
	\begin{align*}
		\fint_{B(y, 2^k r_0)} v^2 \ge \bigl( 1 - 3 \tilde{\delta}^{1/2}  \bigr) \fint_{B(y, 2^k r_0)} u^2,
	\end{align*}
	and we conclude that for $0 \le k \le 3$,
	\begin{align*}
		\abs{ N_v(y, 2^kr_0) - N_u(y,2^kr_0)} \le C \tilde{\delta}^{1/2},
	\end{align*}
	for some constant $C \ge 1$ not depending on $N_0$, which, from the bounds on $N_u(y, r)$ and the choice of $\delta$ implies
	\begin{align*}
		\ceil{N_0} + 7/16  & \le N_v(y, 2^k r_0) \le \ceil{N_0} + 9/16, \; \; 0 \le k \le 3.
	\end{align*}

	Let $\tilde{v}$ be the odd reflection of $v$ about $B(y, 16r_0) \cap \{(z',z_n) \; : \; z_n = y_n\}$, so that $\tilde{v}$ is harmonic in $B(y, 16  r_0)$. Finally, we recall that the definition of $N_v$ is precisely such that
	\begin{align*}
		(2 \log 2 )N_v(y, r) = \log \left( \frac{ \fint_{B(y,2r)} v^2 }{ \fint_{B(y,r)} v^2  }  \right) = \log \left( \frac{ \fint_{B(y,2r)} \tilde{v}^2 }{ \fint_{B(y,r)} \tilde{v}^2  }  \right) = \int_{r}^{2r} \frac{2 N_{\tilde{v}}^{\mathrm{KN}}(t)}{t} \; dt. 
	\end{align*}
	In particular, since $\tilde{v}$ is harmonic, the function $N_{\tilde{v}}^{\mathrm{KN}}(\cdot)$ is non-decreasing, and we have that
	\begin{align*}
		(2 \log 2) N_v(y, r_0  ) = \int_{  r_0}^{2  r_0} \frac{2 N_{\tilde{v}}^{\mathrm{KN}}(t)}{t} \; dt \le (2 \log 2) \,N_{\tilde{v}}^{\mathrm{KN}}(2  r_0), \\
		(2 \log 2) N_{v}(y, 8 r_0  )= \int_{ 8 r_0}^{16  r_0} \frac{2 N_{\tilde{v}}^{\mathrm{KN}}(t)}{t} \; dt \ge (2 \log 2) \,N_{\tilde{v}}^{\mathrm{KN}}(8 r_0),
	\end{align*} 
	which gives us that 
	\begin{align*}
		\ceil{N_0}+ 7/16 \le	N_{\tilde{v}}^{\mathrm{KN}}(t) \le \ceil{N_0} + 9/16, \; \; t \in (2r_0, 8r_0).
	\end{align*}
	Since $\ceil{N_0}$ is a natural number, this gives us a contradiction to Lemma \ref{lem:appendix}, completing the proof of \eqref{eq:claim_l28} and, thus, of the lemma.
    
\end{proof}

\section{Proof of the main result}\label{sec:main}

With our lemmas in hand, we now have the means to find the existence of a ``very good'' subcube. This will be the main tool in the proof of Theorem \ref{thm:main_intro}. In what follows, we denote by $\sigma = \HD^{n-1}|_{\partial \Omega}$ the surface measure on the boundary. We also remark that the values of the parameters $N_0$ and $k_0$ will be fixed at the end of the argument; nevertheless, for the sake of exposition, we use the same notation for constants playing analogous roles in the various statements.

\begin{lemma}[Existence of a very good subcube]\label{lem:reduction}
	There exists $N_0 > 1$, $k_0 \ge 3$ so that whenever $k \ge k_0$, there exists $\tau_0(N_0, k) \in (0,1)$ sufficiently small and $K(k, n) \ge 1$ large enough so that the following holds. 
	
	Let $\gamma \in (0,1)$. Then whenever $\Omega$ and $u$ satisfy \eqref{cond:small_lip} and \eqref{cond:u_dirichlet} with $\tau < \tau_0$, and in addition,
	\begin{enumerate}[(a)]
		\item $Q$ is a standard cube centered on $\partial \Omega$,
		\item $F\subset \partial \Omega$ is Borel with $\sigma(F \cap Q) \ge \gamma \sigma(Q)$,
		\item \label{hp:l31_c} $N_u^*(Q) > 2 N_0$,
	\end{enumerate}
	then denoting $N^* = N_u^*(Q)$, we have that there is a chain of at most $\ell \le K (\log(N^*) + \log(1/\gamma)) $ nested cubes, 
	\begin{align*}
		Q = q_0 \supset q_1 \supset \cdots \supset q_\ell, \; \; q_{i} \in \mathcal{D}_{k}^{\partial \Omega}(q_{i-1}) \text{ for } 1 \le i \le \ell,
	\end{align*}
	satisfying the following conditions:
	\begin{enumerate}[(i)]
		\item\label{item_1_rel_density} $\sigma(F \cap q_\ell) \ge (\gamma/2) \sigma(q_\ell)$, 
		\item $\sum_{h=0}^{\ell} N_u^*(q_h) \le \tfrac{K}{\gamma}\left( N_0 + \log(1/\gamma) \right) N^*$, and 
		\item $N_u^*(q_\ell) \le 2 N_0 $.
	\end{enumerate}
\end{lemma}
\begin{proof}
	First, we choose $N_0, k_0$ large enough so that the hyperplane Lemma \ref{lem:hyperplane_lem} holds, and fix $k \ge k_0$.
    
    We fix $k\geq k_0$ and, by continuity, choose $\varepsilon=\epsilon(k,n) \in (0,1)$ such that
	\begin{align}\label{eqn:eps_k0}
		\left( (1+ \epsilon) \,  \frac{ 2^{k(n-1)} - 1}{  2^{k(n-1)} } + \frac{1}{2}  \frac{1}{2^{k(n-1)}} \right) =  1- \frac{1}{4}\, \frac{1}{2^{k(n-1)}}\eqqcolon 1-a < 1 
	\end{align}
	holds. We also choose $\tau_0(N_0, k)$ small depending on $\epsilon$, $N_0$, and $k$ so that Lemmas \ref{lem:almost_monotonicity}, \ref{lem:hyperplane_lem}, and \ref{lem:true_bdd} hold with these corresponding parameters.
	
	\vspace{0.5em}
	
	\textbf{Step one:} Our first goal is to show that for each large integer $\ell \ge 1$ and a proper choice of $M>1$    , there exist many cubes $q \in \mathcal{D}_{\ell k}^{\partial \Omega}(Q)$ for which
	\begin{align*}
		\sum_{ q \subset \hat{q} \subset Q  } N_u^*(q) \le M N^*,
	\end{align*}
	where the sum is taken over cubes of each generation $\mathcal{D}_{\ell' k}^{\partial \Omega}(Q)$ with $1 \le \ell' \le \ell$. 
    We use a \textit{probabilistic approach}. Our probability space $(\Xi, \mathbb P, \mathcal M)$ will be discrete: 
    \begin{itemize}
        \item the event space $\Xi$, is simply the $(n-1)$-dimensional cube $\pi(Q)$,
        \item the probability measure $\mathbb{P} = \HD^{n-1}|_{\pi(Q)}/\HD^{n-1}(\pi(Q))$ is the uniform measure on this cube, and
        \item the $\sigma$-algebra $\mathcal{M}$ is the finite algebra consisting of all finite unions of the dyadic subcubes in $\mathcal{D}_{\ell k}(\pi(Q))$.
    \end{itemize}
    Notice that there is a natural one-to-one correspondence between the cubes in $\mathcal{D}_{\ell k}(\pi(Q))$ and those in $\mathcal{D}_{\ell k}^{\partial \Omega}(Q)$, simply by lifting subcubes from $\pi(Q)$ to the Lipschitz graph $\partial \Omega$ via the map $\phi$. Next, we define a sequence of random variables, which requires us to define good and bad cubes. 
	
	With the initial top cube $Q$ fixed, we consider the $2^{k(n-1)}$ children $q \in \mathcal{D}_{k}^{\partial \Omega}(Q)$. By Lemma \ref{lem:hyperplane_lem}, there is at least one child $\overline{q} \in \mathcal{D}_{k}^{\partial \Omega}(Q)$ for which 
	\begin{equation}\label{eq:propagation_freq_good}
		N_u^*(\overline{q}) \le N_u^*(Q)/2,
	\end{equation}
	while for the rest of the $q \in \mathcal{D}_{k}^{\partial \Omega}(Q)$, we know that 
    \begin{equation}\label{eq:propagation_freq_bad}
        N_u^*(q) \le (1 + \epsilon)\,  N_u^*(Q),
    \end{equation}
    by Lemma \ref{lem:almost_monotonicity}. We make a choice of any such $\overline{q}$ for which \eqref{eq:propagation_freq_good} occurs, and call $\overline{q}$ \textit{good}, while the remaining $2^{k(n-1)} -1$ cubes are \textit{bad}. Hence, we note that 
    \begin{equation}\label{eq:probability_good_bad}
        \mathbb P\bigl[\pi(q):q\in \mathcal D^{\partial \Omega}_k(Q), q\text{ good}\bigr]= \frac{1}{2^{k(n-1)}}, \quad  \mathbb P\bigl[\pi(q):q\in \mathcal D^{\partial \Omega}_k(Q), q\text{ bad}\bigr]= 1- \frac{1}{2^{k(n-1)}}.
    \end{equation}

	Iterating this procedure, suppose that after $h \in \N$ steps, we have a subdivision of $Q \cap \partial \Omega$ into the dyadic system $\mathcal{D}_{h k}^{\partial \Omega}(Q)$ of $2^{hk(n-1)}$ cubes $q$, which are standard and centered on $\partial \Omega$. Moreover, each such $q$ is associated with a chain of cubes 
	\begin{align}\label{eqn:chain}
		q_0 = Q, \; \; q = q_h \in \mathcal{D}_{k}^{\partial \Omega}(q_{h-1}),  \; \; q_i \in \mathcal{D}_{k}^{\partial \Omega}(q_{i-1}), \; \; 1 \le i \le h,
	\end{align}
	and we have a system of labeling cubes ``good'' and ``bad'' as follows. For each $1 \le i \le h$ and $q_{i-1}$, there are $2^{k(n-1)}$ descendants of $q_{i-1}$ in $\mathcal{D}_{k}^{\partial \Omega} (q_{i-1})$. In the case that $N_u^*(q_{i-1}) \le N_0$, we choose any fixed single cube in $\mathcal{D}_{k}^{\partial \Omega}(q_{i-1})$ to be called \textit{``good''}, while the rest are \textit{``bad''}. In the case that $N_u^*(q_i) > N_0$, then Lemma \ref{lem:hyperplane_lem} applies, and there exists a choice of some cube $\overline{q} \in \mathcal{D}_{k}^{\partial \Omega}(q_{i-1})$ for which 
	\begin{align*}
		N_u^*(\overline{q}) \le N_u^*(q_{i-1})/2
	\end{align*} 
	and so choosing any such fixed cube to be labeled ``good,'' the rest are labeled ``bad'' and, by \eqref{eqn:almost_monotonicity}, satisfy instead the looser bound $N_u^*(q) \le (1+\epsilon) N_u^*(q_{i-1})$. Notice that $q_{i-1}$ has one good child, and $2^{k(n-1)} - 1$ bad children in $\mathcal{D}_{k}^{\partial \Omega}(q_{i-1})$. 
	
	For each cube $\check{q} \in \mathcal{D}_{\ell k}(\pi(Q))$, there corresponds a unique cube $q \in \mathcal{D}_{\ell k}^{\partial \Omega}(Q)$ which is the lift of $\check{q}$ to $\partial \Omega$. Such a $q$ comes with a chain,
	\begin{align}\label{eqn:chain_label}
		q = q_\ell \subset q_{\ell-1} \subset \dotsc \subset q_1 \subset q_0 = Q, \; \; q_i \in \mathcal{D}_{k}^{\partial \Omega}(q_{i-1}), \; 1 \le i \le \ell,
	\end{align}
	and moreover, yields a random sequence 
	\begin{align*}
        ( a_1(\check{q}) , a_2(\check{q}), \dotsc, a_\ell(\check{q}) )\in \{0,1\}^\ell,
	\end{align*}
	where $a_i(\check{q}) = 0$ if $q_i$ is ``good,'' and $a_i(\check{q}) = 1$ if $q_i$ is ``bad.'' 
     We define the random variables $\check{a_i}$ by
     \[
         \check{a_i}(z)=a_i(\check{q}) \quad\textup{if}\,z\in\check{q}\in\mathcal{D}_{\ell k}(\pi(Q)).
     \]
     
     Notice also that the random variables $\check{a_i}(\cdot)$ are independent by the choice of good and bad cubes. 

    As discussed above, the upper bound on the frequency associated with a cube propagates with a factor that can be either $(1+\varepsilon)$ or $1/2$. So, to track this effect along sequences of nested good and bad cubes, for each $1 \le h \le \ell$, we first define the random variable $Z_h$ by 
	\begin{equation}\label{eq:definition_Z_h}
		Z_h \coloneqq (1 + \epsilon)^{  \sum_{i=1}^h \check{a_i}}  (1/2)^{\sum_{i=1}^{h} (1 - \check{a_i})}=\prod_{i=1}^h (1+\varepsilon)^{\check{a_i}}\, (1/2)^{1-\check{a_i}}.
	\end{equation}
	In particular, we have $Z_1= (1+\varepsilon)^{\check{a_i}}\, (1/2)^{1-\check{a_i}}$, so \eqref{eq:probability_good_bad} and the choice of $\varepsilon$ yield
    \[
        \mathbb{E}[Z_1] = (1 + \epsilon)\Bigl(1 - \frac{1}{2^{k(n-1)}}\Bigr) + \frac{1}{2}\, \frac{1}{2^{k(n-1)}} \overset{\eqref{eqn:eps_k0}}{=} (1-a) < 1
    \]
    and, by the independence of the random variables $\check{a_i}$, we conclude that $\mathbb{E}[Z_h] =(1 - a)^h$.

    For $1\le h\le\ell$ we consider the random variable $N_h$ given by
    \[
N_h(z)\coloneqq N^*_u(q),\qquad \textup{if}\, z\in \check q\in \mathcal D_{hk}(\pi(Q)).
    \]
    We claim that its expectation satisfies
	\begin{align}\label{eqn:expec_N_h}
		\mathbb{E}[ N_h  ] \le 2 N_0 + \mathbb{E}[Z_h]N^* \le 2 N_0 + (1-a)^h N^*.
	\end{align}
	Indeed, for each $\check{q} \in \mathcal{D}_{hk}(\pi(Q))$, either some ancestor $\overline{q}$ of $q$ satisfies $N^*(\overline{q}) \le N_0$, in which case Lemma \ref{lem:true_bdd} implies $N_u^*(q) \le 2N_0$, or the upper bound on $N_u^*(q)$ depends on the amount of good and bad cubes in the chain associated with $\check q$, and by the construction of $Z_h$ we obtain, for each $z\in\check{q}$, $N_h(z)=N_u^*(q) \le Z_h(z) N^*$. Thus we have, for all $\check{q}\in\mathcal{D}_{hk}(\pi(Q))$ and all $z\in \check{q}$, $N_h(z) = N_u^*(q) \le 2 N_0 + Z_h(z) N^*$, and so \eqref{eqn:expec_N_h} follows readily from the estimate on $\mathbb{E}[Z_h]$.
    
    Now for $M > 1$, we estimate the probability of the event by Markov's inequality and \eqref{eqn:expec_N_h}, and obtain
	\begin{equation}\label{eqn:event_sum_large}
		\begin{split}
			\mathbb{P} \big [ \big \{ \sum_{h=1}^{\ell} N_h > M N^*  \big \}    \big ] & \le (MN^*)^{-1}\,  \mathbb{E} \big [ \sum_{h=1}^\ell N_h  \big ] \\
			& \le \frac{2 N_0 \ell }{M N^*} + \frac{\sum_{h=1}^{\infty } (1-a)^h  }{M} \le \frac{2 N_0 \ell}{ MN^*} + \frac{(1-a)}{aM},
		\end{split}
	\end{equation}
    where $(1-a)/a= 2^{k(n-1)+2}-1\approx_{k,n} 1$ by the choice of $a$ in \eqref{eqn:eps_k0}, and we recall that $2N_0/N_*<1$ by hypothesis \ref{hp:l31_c}. Of course we shall soon use the above for $M$ sufficiently large to find many cubes where $\sum_{h=1}^\ell N_h$ is controlled in terms of $N^*$.

	\vspace{0.5em}

	\textbf{Step two:} 
    Now, for $\ell$ large enough, we want to control the number of cubes $q\in \mathcal D^{\partial \Omega}_{\ell k}(Q)$ such that $N^*_u(q)>2 N_0$. With the same probability space $(\Xi, \mathbb{P}, \mathcal{M})$ as in Step one, and still identifying cubes $\check{q} \in \mathcal{D}_{\ell k}(\pi(Q))$ with their lift $q \in \mathcal{D}_{\ell k}^{\partial \Omega}(Q)$, we again consider the random variable $Z_h$ as in \eqref{eq:definition_Z_h}. We recall that it satisfies $\mathbb{E}[Z_h] = (1-a)^h$. Moreover, we define $b=b(k,n)\coloneqq a/(2-a) \in (0,1)$, and note that we have the identity $(1-a)/(1-a/2) = 1-b$. Then, Markov's inequality gives
	\begin{align*}
		\mathbb{P}[\{Z_h > 1/N^* \}  ] \le N^* (1-a)^h = N^* (1-a/2)^h (1-b)^h.
	\end{align*}  
	    If we choose $K(k,n) \ge 1$ large enough so that $1 + K \log(1-a/2) \le 0$ and let $\ell \ge K \log(N^*)$, we deduce that 
	\begin{align*}
		\mathbb{P}[ \{ Z_\ell  > 1/N^* \}] \le (1 - b)^\ell.
	\end{align*}
	In particular, we see that the number of cubes $\check{q} \in \mathcal{D}_{\ell k}(\pi(Q))$ for which  $Z_\ell > 1/N^*$ holds in $\check{q}$ is less than 
	\begin{align*}
		(1-b)^\ell 2^{\ell k(n-1)} = 2^{\ell k(n-1-\mu)},
	\end{align*}
	for  $\mu=\mu(k, n)\coloneqq k^{-1}\, \log_2(1/(1-b))  > 0$. Applying the definition of $Z_\ell$, we conclude that for any $\check{q}$ for which $Z_\ell \le 1/N^*$ in $\check{q}$, either one of its corresponding ancestors $q_i$, $1 \le i \le \ell$ is good because $N_u^*(q_i) \le N_0$ (in which case $N_u^*(q) \le 2N_0$) or, in the other case, for $z\in\check{q}$, we see that 
	\begin{align*}
		N_u^*(q) \le Z_\ell(z)  N_u^*(Q) \le 1. 
	\end{align*}
	We conclude that
	\begin{align}\label{eqn:number_nonbdd_cubes}
		\# \{q \in \mathcal{D}_{\ell k}^{\partial \Omega}(Q) \; : \; N_u^*(q) > 2 N_0 \} \le 2^{\ell k(n-1-\mu)}, \; \quad \text{ for }\ell \ge K \log(N^*).
	\end{align}
	
	\vspace{0.5em}

	\textbf{Step three:} Here, we combine the two main estimates of the previous steps to find our desired cube by a simple counting argument, provided that $\ell \ge K (1 + \log(N^*) +  \log(1/\gamma) )$. For $\lambda>1$, we say that a cube $q \in \mathcal{D}_{\ell k}^{\partial \Omega}(Q)$ is $\lambda$-\textit{very good} if
	\begin{align}\label{eqn:very_good}
		N_u^*(q) \le 2 N_0  \; \text{ and }  \; \sum_{h=0}^{\ell} N_u^*(q_h) \le (\lambda +1) N^*, 
	\end{align}
	where $\{q_i\}$ is the chain of cubes as in \eqref{eqn:chain_label}. By \eqref{eqn:number_nonbdd_cubes}, we see that the number of cubes in $\mathcal{D}_{\ell k}^{\partial \Omega}(Q)$ that fail the first condition in \eqref{eqn:very_good} is at most
	$2^{\ell k(n-1 - \mu)}$. An analogous argument using Markov's inequality as in \eqref{eqn:event_sum_large} implies that number of cubes in $\mathcal{D}_{\ell k}^{\partial \Omega}(Q)$ which fail the second condition in \eqref{eqn:very_good} is at most \[2^{\ell k (n-1)}\left( (2N_0 \ell)/(\lambda N^*) + (1-a)/(a \lambda )  \right).\]
    
    We recall that by assumption \ref{hp:l31_c} we have $2N_0/N_*<1$, and that \eqref{eqn:eps_k0} implies $1\lesssim_{k,n} a<1$. Thus, we conclude that the number of $\lambda$-very good cubes is at least 
	\begin{equation}\label{eq:estimate_number_lambda_v_good_cubes}
		2^{\ell k(n-1)}\left ( 1 - \frac{1}{2^{\ell k \mu}}  - \lambda^{-1} \left( \frac{2N_0 \ell }{N^*} + \frac{1-a}{a}  \right) \right ) \approx_{\ell, k, n} 2^{\ell k(n-1)},
	\end{equation}
	for $\ell$ large and $\lambda \gg 1$ (depending on $\ell$, $n$, and $k$). To complete the proof of the Lemma we are left with proving that, for a proper choice of $\lambda$, at least one of these $\lambda$-very good cube has the property \ref{item_1_rel_density}. For this purpose, we compare \eqref{eq:estimate_number_lambda_v_good_cubes} with the number of cubes $q \in \mathcal{D}_{\ell k}^{\partial \Omega}(Q)$ with relative density at least $\gamma/2$; if $\mathcal{I} \subset \mathcal{D}_{\ell k}^{\partial \Omega}(Q)$ is the set of cubes satisfying $\sigma(q \cap F) \ge (\gamma/2) \sigma(q)$, then we necessarily have 
	\begin{align*}
		\gamma \sigma(Q) \le \sigma(F \cap Q) & = \sum_{q \in \mathcal{D}_{\ell k}^{\partial \Omega}(Q) \setminus \mathcal{I}} \sigma(F \cap q) + \sum_{q \in  \mathcal{I}} \sigma(F \cap q) \\
		& < (\gamma /2) \sigma(Q) + \sum_{q \in \mathcal{I}} \sigma(q),
	\end{align*}
	which implies that $\sum_{q \in \mathcal{I}} \sigma(q) \ge (\gamma /2) \sigma(Q)$. Since $ \ell(q)^{n-1} \le \sigma(q) \le 2 \ell(q)^{n-1}$ for $\tau_0$ chosen small enough depending on $n$, we obtain $\# \mathcal{I} > (\gamma /4) 2^{\ell k(n-1)}$.

	We conclude the proof by taking $N_0 \ge e$, and $K(k, n) \ge 1$ large enough so that $ K \mu \ge \log_2(16) = 4 $ to see that if $\ell \ge K (\log(N^*) + \log(1/\gamma)) \ge K + \log(1/\gamma)$, then
	\begin{align*}
		\frac{1}{2^{\ell k \mu}} \le \gamma /16.
	\end{align*}
	Taking $\ell$ to be the smallest such integer, and then choosing $\lambda =(16/\gamma) (2K N_0 + K \log(1/\gamma) + (1-a)/a) $ guarantees that 
	\begin{align*}
		\lambda^{-1}  \left( \frac{2N_0 \ell }{N^*} + \frac{1-a}{a}  \right) \le \gamma/16.
	\end{align*} 
	So, \eqref{eq:estimate_number_lambda_v_good_cubes} together with the two previous bounds imply that the number of $\lambda$-very good cubes in $\mathcal D_{\ell k}^{\partial \Omega}(Q)$ is at least $2^{\ell k(n-1)} ( 1 - \gamma/4)$. 
	The pigeon-hole principle then shows there exists some $\lambda$-very good cube $q \in \mathcal{D}_{\ell k}^{\partial \Omega}(Q)$, which also has the large density condition, $\sigma(F \cap q) \ge (\gamma/2) \sigma(q)$. Recalling \eqref{eqn:very_good} and the definition of $\lambda$, we see that this gives us that 
	\begin{align*}
		N_u^*(q) \le 2 N_0,\qquad  \; \; \sum_{h=0}^\ell N_u^*(q_h) \le \frac{\tilde{K}}{\gamma}  \left( N_0 +  \log(1/\gamma) \right)  N^*,
	\end{align*}
	for some other constant $\tilde{K} > 1$ depending just on $n$ and $k$, completing the proof of the Lemma. 
\end{proof}

By iterating Lemma \ref{lem:reduction} just a few times, we can in fact gain essentially the same conclusion, but with a final cube for which $u$ is \textit{signed}, and there is no restriction on $N_u^*(Q)$ being larger than $2N_0$. In this following Lemma, we shall also need the second hyperplane Lemma \ref{lem:hyperplane_lem_2}.
\begin{cor}\label{cor:main_tool}
	There exists $k_0 \ge 3$ so that whenever $k \ge k_0$, there exists $\tau_0(k, n) \in (0,1)$ sufficiently small and $K(k, n) \ge 1$ large enough so that the following holds. 
    
	Let $\gamma \in (0,1]$. Then whenever $\Omega$ and $u$ satisfy \eqref{cond:small_lip} and \eqref{cond:u_dirichlet} with $\tau < \tau_0$, and in addition,
	\begin{enumerate}[(a)]
		\item $Q$ is a standard cube centered on $\partial \Omega$,
		\item $F \subset \partial \Omega$ is Borel with $\sigma(F \cap Q) \ge \gamma \sigma(Q)$,
	\end{enumerate}
	then denoting $N^* = N_u^*(Q)$, we have that there is a chain of at most $\ell \le K (\log(N^*) + \log(1/\gamma)) $ nested cubes, 
	\begin{align*}
		Q = q_0 \supset q_1 \supset \cdots \supset q_\ell, \; \; q_{i} \in \mathcal{D}_{k}^{\partial \Omega}(q_{i-1}) \text{ for } 1 \le i \le \ell,
	\end{align*}
	satisfying the following conditions:
	\begin{enumerate}[(i)]
		\item $\sigma(F \cap q_\ell) \ge (\gamma/4) \sigma(q_\ell)$, 
		\item $ \sum_{h=0}^\ell N_u^*(q_h) \le \tfrac{K}{\gamma}( 1 + \log(1/\gamma)) N^*  $,
		\item $u$ has no zeros in $\Omega \cap q_{\ell}$.
	\end{enumerate}
\end{cor}

\begin{proof}
	Our goal is to apply Lemma \ref{lem:reduction}, and then argue using Lemma \ref{lem:hyperplane_lem_2}, but first we need to choose our parameters carefully. First, choose $N_0 \ge 1$ and $k_0 \ge 3$ large as in Lemmas \ref{lem:hyperplane_lem} and \ref{lem:reduction}, fix any $k \ge k_0$, and then choose $\tau_0(N_0, k) \in (0,1)$ small enough and $K(k) \ge 1$ large enough so the conclusions of both Lemmas hold. Also, we choose $k$ larger and  $\tau_0$ smaller if necessary so that Lemmas \ref{lem:hyperplane_lem_2} and \ref{lem:true_bdd} hold with cubes of maximal doubling index bounded by $4N_0$.  By choosing $\tau_0$ even smaller if necessary (depending on $k$), we can guarantee that 
	\begin{align}\label{eqn:defn_bp}
		\frac{   (1 + \tau_0^{2})^{-1/2}  - 2^{-k(n-1)-1}}{ 1 - 2^{-k(n-1)}   } \eqqcolon (1 + b) > 1,
	\end{align}
	for some $b = b(k, n) > 0$. Our first claim is the following.
	\vspace{0.5em}
	
	\textbf{Claim 1:} Let $Q$ be a standard cube centered on $\partial \Omega$ for which $N_u^*(Q) \le 4 N_0$ and $\sigma(F \cap Q) \ge \gamma \sigma(Q)$ for some $\gamma \in (0,1)$. Then there exists $q \in \mathcal{D}_k^{\partial \Omega}(Q)$ for which either 
	\begin{enumerate}[(i')]
		\item  $u$ does not change sign in $q \cap \Omega$, and $\sigma(F \cap q) \ge (\gamma/2) \sigma(q)$, or \label{claim1:ip}
		\item $\sigma( F\cap q) \ge (1 + b) \gamma \sigma(q)$, where $b$ is defined as in \eqref{eqn:defn_bp}. \label{claim1:iip}
	\end{enumerate}
    
	\textit{Proof of Claim 1.}
	By Lemma \ref{lem:hyperplane_lem_2}, there exists $\overline{q} \in \mathcal{D}_k^{\partial \Omega}(Q)$ for which $u$ does not change sign in $\overline{q}$, so we may also assume that $\sigma(F \cap \overline{q}) < (\gamma/2) \sigma(\overline{q})$ otherwise we are finished with the proof. Recall that since $\partial \Omega$ is a $\tau$-Lipschitz graph, for any standard cube $q$ the area formula yields 
	\begin{align*}
		\ell(q)^{n-1} \le \sigma(q) \le (1 + \tau_0^2)^{1/2}\,  \ell(q)^{n-1},
	\end{align*}
    so we have
    \begin{equation*}
        \begin{split}
            \sum_{q \in \mathcal{D}_k^{\partial \Omega}(Q)\setminus \{\overline{q}\}}\sigma(q) &\leq (1+\tau^2_0)^{1/2}\,  \sum_{q \in \mathcal{D}_k^{\partial \Omega}(Q)\setminus \{\overline{q}\}} \ell(q)^{n-1} \\
            &= (1+\tau^2_0)^{1/2} (1 - 2^{-k(n-1)})\,  \ell(Q)^{n-1}.
        \end{split}
    \end{equation*}
    
	Using essentially the same computation at the end of the proof of Lemma \ref{lem:reduction}, we see that there must be a different cube with larger density; if we define $\theta >0$ by $\gamma \theta \coloneqq \max_{q \in \mathcal{D}_k^{\partial \Omega}(Q) \setminus \{\overline{q}\}} \sigma(F \cap q)/\sigma(q)$, then we have 
	\begin{align*}
		\gamma \ell(Q)^{n-1} \le \gamma \sigma(Q) & \le \sigma(F \cap Q) \\
		& = \sigma(F \cap \overline{q}) +  \sum_{q \in \mathcal{D}_k^{\partial \Omega}(Q) \setminus \{\overline{q}\}} \sigma(F \cap q) \\
		& < (\gamma/2) \sigma(\overline{q}) + \theta \gamma \sum_{q \in \mathcal{D}_k^{\partial \Omega}(Q) \setminus \{\overline{q}\}} \sigma(q) \\
		& \le \frac{\gamma (1 + \tau_0^2)^{1/2}\ell(Q)^{n-1}}{ 2^{k(n-1)+1}} + \theta \gamma (1 + \tau_0^2)^{1/2} (1 - 2^{-k(n-1)})\, \ell(Q)^{n-1},
	\end{align*}
	which implies that 
	\begin{align*}
		\gamma \, \Bigl ( 1 - \frac{(1  + \tau_0^2)^{1/2}}{2^{k(n-1)+1}}    \Bigr )\, \ell(Q)^{n-1} < \gamma \theta (1 - 2^{-k(n-1)})  (1  + \tau_0^2)^{1/2}\, \ell(Q)^{n-1}.
	\end{align*}
	In other words, we have the bound
	\begin{align*}
		\theta > \frac{   (1 + \tau_0^{2})^{-1/2}  - 2^{-k(n-1)-1}}{ 1 - 2^{-k(n-1)}   } = (1 + b) > 1,
	\end{align*}
	by choosing $\tau_0$ as in \eqref{eqn:defn_bp}, and so the existence of $q$ is proved by the definition of $\theta$.  \qedsymbol
	
	\vspace{0.5em}
	Returning to the proof of the Corollary, we now claim the following: 
	\vspace{0.5em}
	
	\textbf{Claim 2:} There exists a constant $K_1(k) \ge 1$ so that the following holds. Let $Q$ be a standard cube centered on $\partial \Omega$ for which $N_u^*(Q) \le 2 N_0$ and $\sigma(F \cap Q) \ge \gamma \sigma(Q)$ for some $\gamma > 0$. Then there is a chain of at most $\ell \le K_1( 1 + \log(1/\gamma))$ cubes,
	\begin{align*}
		Q = q_0 \supset q_1 \supset \cdots \supset q_\ell, \; \; q_{i} \in \mathcal{D}_k^{\partial \Omega}(q_{i-1}), \text{ for } 1 \le i \le \ell
	\end{align*}
	so that 
	\begin{enumerate}[(i'')]
		\item $\sigma(F \cap q_\ell) \ge (\gamma/2) \sigma(q_\ell)$,
		\item $N_u^*(q_i) \le 4 N_0$ for each $1 \le i \le \ell$,		
		\item $u$ does not change sign in $q_\ell \cap \Omega$. 
	\end{enumerate}
	\textit{Proof of Claim 2.}
	Let such a $Q$ be given, and set $q_0 = Q$. First, Lemma \ref{lem:true_bdd} implies that $N_u^*(q) \le 4 N_0$ for each $q \in \mathcal{D}_h^{\partial \Omega}(Q)$ and any $h \ge k$. Applying Claim 1 to $Q = q_0$, we know that there exists $q_1 \in \mathcal{D}_k^{\partial \Omega}(q_0)$ so that either \ref{claim1:ip} or \ref{claim1:iip} holds; if the first alternative holds then we are done, so we assume instead $q_1$ satisfies the conclusion \ref{claim1:iip}, i.e.,
	\begin{align*}
		\sigma(F \cap q_1) \ge (1+b) \gamma \, \sigma(q_1).
	\end{align*}
	Repeating this dichotomy $m-1$ more times, we construct a sequence of cubes
	\begin{align*}
		Q = q_0 \supset q_1 \supset \cdots \supset q_m, \; \; q_i \in \mathcal{D}_{k}^{\partial \Omega}(q_{i-1}) \text{ for } 1 \le i \le m-1,
	\end{align*}
	for which $N_u^*(q_i) \le 4N_0$ for $1 \le i \le m$, and for each such $q_i$ either one of the alternatives \ref{claim1:ip} or \ref{claim1:iip} holds. If we fix $m = \ceil{ 1 + \log(1/\gamma)/\log(1+b)}$, and alternative \ref{claim1:iip} always holds for each cube $q_i$ of the chain, we get that 
	\begin{align*}
		1 \ge \frac{ \sigma(F \cap q_m)  }{\sigma(q_m)} \ge (1 + b)^m \gamma  > 1,
	\end{align*}
	a contradiction. Hence, there is a minimal index $1 \le i_0 \le m$ for which \ref{claim1:ip} holds. In particular, for this index $i_0$ we have $N_u^*(q_{i_0}) \le 4N_0$ and 
	\begin{align*}
		 \; \; \frac{\sigma(F \cap q_{i_0})}{\sigma(q_{i_0})} \ge \frac{\sigma( F \cap q_{i_0-1}  )}{2  \sigma(q_{i_0-1})  } \ge (1 + b)^{i_0-1} \gamma/2 \ge \gamma/2.
	\end{align*}
	Recalling the definition of $m$ and using the fact that $b$ depends only on $n$ and $k$, we have thus found our chain of cubes, $q_0 \supset \cdots \supset q_{i_0} = q_\ell$. \qedsymbol
	
	\vspace{0.5em}
	
	One now sees that the Corollary follows directly from Claim 2, or Lemma \ref{lem:reduction} followed by Claim 2. Here, notice that we use that the bound $N_u^*(Q) \gtrsim 1$ is uniform, namely it does not depend on the harmonic function $u$.
\end{proof}

To prove our main Theorem, we need to first prove the analogous statement for \textit{signed} solutions, which turns out to be much simpler, since we may use Dahlberg's Theorem (see \cite{Dah77}). Before stating and proving it (see Proposition \ref{prop:main_with_sign}), we briefly sketch how such a Theorem is useful in our setting.

First, notice that if we had smallness of $|\partial_\nu u|$ on a surface ball, we could quantify the smallness of $u$ in a nearby ball by using, for example, the quantitative Cauchy uniqueness result in \cite[Lemma 4]{AEWZ}. We adapt here the statement of their Lemma to our setting and our notation.
\begin{lemma}\label{lem:cu}
	Assume that $\Omega$ and $u$ satisfy \eqref{cond:small_lip} and \eqref{cond:u_dirichlet}, for $x\in \partial \Omega$ and $R>0$. Fix $z \in  B(x,R/64)\cap\partial\Omega$ and $0 < r < 10^{-3}(1+\tau)^{-1}R$.
	There exist constants $C > 1$ and
	$\theta \in (0,1)$, both depending only on $n$ and $\tau$, such that 
	\[
	\|u\|_{L^2(B(z,r) \cap \Omega)}
	\leq C r^{3\theta/2}
	\|\partial_\nu u\|_{L^2(B(z, 6r)\cap\partial\Omega)}^{\theta}
	\|u\|_{L^2(B(z,8r) \cap \Omega)}^{1-\theta}.
	\]
\end{lemma}
Although we only assume the smallness of $|\partial_\nu u|$ in a measurable subset $F$ of $\partial\Omega$, if $u$ is nonnegative, then $d\mu\coloneqq -\partial_\nu u\,d\sigma$ is a nonnegative measure. Moreover, by Dahlberg's theorem and the boundary Harnack principle, $-\partial_\nu u$ is a Muckenhoupt weight with respect to $\sigma$. Using this fact, we will prove that the smallness of $-\partial_\nu u$ on $F$ propagates, in the sense of smallness of the measure $\mu$, to a full surface ball $B(z,6r)\cap\partial\Omega$. Therefore, Lemma~\ref{lem:cu} will allow us to obtain the smallness of $u$ inside $\Omega$. 

With our strategy in mind, we now move to introducing the tools that we need. 
We will use the following quantitative version of Dahlberg's Theorem, which can be found in the book~\cite{PT26}, in its dedicated section. We also refer the reader to \cite{PT26} for the definitions of harmonic measure, Green's function, and their properties.
\begin{thm}
	\label{thm:dahlberg}
	Assume that $\Omega$ satisfies \eqref{cond:small_lip}, for $x\in \partial \Omega$ and $R>0$.
	Let $X_0\in\Omega\cap B(x,R/2)$ be such that
	\[
	   \dist(X_0,B(x,R/4)\cap\partial\Omega) \geq R/8.
	\]
	Let $\omega^{X_0}$ denote the harmonic measure for $\Omega$ with
a pole at $X_0$. Then:
	\begin{enumerate}
		\item[(a)]
		$\omega^{X_0}|_{B(x,R/2)\cap\partial\Omega}$ and $\sigma|_{B(x,R/2)\cap\partial\Omega}$ are mutually absolutely continuous. Moreover, letting $G(X_0,\cdot)$ be the Green's function with pole at $X_0$ and setting $k^{X_0}=\frac{d\omega^{X_0}}{d\sigma}$, we have the identity
		\[
		      k^{X_0}(z) = -\partial_\nu G( X_0,z),\quad z\in B(x,R/2)\cap\partial\Omega.
		\]
		
		\item[(b)]
		The Poisson kernel $k^{X_0}=d\omega^{X_0}/d\sigma$ satisfies the following reverse Hölder inequality
		\begin{equation}\label{eqn:rh}
			\left(
			\fint_{B\cap\partial\Omega}\bigl(k^{X_0}\bigr)^2\,d\sigma\right)^{1/2} \leq C_1
			\fint_{B\cap\partial\Omega} k^{X_0}\,d\sigma,    \end{equation}
		for all Euclidean balls $B$ centered at $\partial\Omega$ and contained in $B(x,R/8)$.
		Here $C_1$ depends only on $n$ and $\tau$.
	\end{enumerate}
\end{thm}
\begin{rmk}
	Dahlberg's theorem was originally stated for a Lipschitz domain $\Omega$, while here we only assume that $\partial\Omega\cap B(x,R)\in\Lip(\tau)$. However, after using the boundary Harnack principle (see~\cite{JK82}) to compare the Green's function for $\Omega$ with the Green's functions for Lipschitz subdomains contained in $B(x,R)\cap\Omega$, we easily obtain Theorem~\ref{thm:dahlberg} by applying Dahlberg's theorem in such subdomains.
\end{rmk}
Let $\phi$ be the $\tau$-Lipschitz function whose graph parametrizes $B(x,R)\cap\partial\Omega$, and set $8\tilde r=R(1+\tau^2)^{-1/2}$. If a nonnegative function $k$ satisfies~\eqref{eqn:rh} for any ball $B\subset B(x,R/8)$, the  function $\tilde k=k\circ\phi$ satisfies an $L^2$-reverse Hölder inequality on Euclidean balls $\tilde B\subset \tilde B(0,\tilde r)\subset \R^{n-1}$, that is,
\[
\left(\fint_{\tilde B} \tilde k^2\,dz\right)^{1/2}\le C_2\fint_{\tilde B} \tilde k\,dz, 
\]
where the constant $C_2$ depends only on $n$, on the constant $C_1$ in~\eqref{eqn:rh}, and on the Lipschitz constant $\tau$. In flat space, classical Muckenhoupt theory (see~\cite{Muc74}) ensures that there is some $1<p<\infty$ such that $\tilde k$ is a local $A_p$-weight in $\tilde B(0,\tilde r)$, that is,  
\[
\sup_{2\tilde B\subset \tilde B(0,\tilde r)} \left(\fint_{\tilde B}\tilde k\,dx\right)\left(\fint_{\tilde B}\tilde k^{-\frac{1}{p-1}}\right)^{\frac{1}{p-1}}\eqqcolon \|\tilde k\|_{A_p(\tilde B(0,\tilde r))}<\infty,
\]
where $p$ and the $A_p$-norm depend only on $C_2$ and $n$. Consequently, setting $r=\tilde r/3$, by~\cite{Muc72} we have that the truncated Hardy-Littlewood maximal function   
\[
M_rg(y)\coloneqq \sup_{0<t<r}\fint_{\tilde B(0,t)}g(z)\,dz,
\]
of any nonnegative measurable function $g$ satisfies
\[
\int_{\tilde B(0,r)}\left|M_rg\right|^p\,\tilde k\,dz\le C_3\int_{\tilde B(0,2r)}|g|^p\,\tilde k\,dz,
\]
where $C_3$ depends only on $n$, $p$, and $\|\tilde k\|_{A_p(\tilde B(0,\tilde r))}$.

By changing coordinates again, we obtain the corresponding boundedness estimate in the weighted $L^p$-space $L^p(B(x,r)\cap\partial\Omega, k\,d\sigma)$ for the truncated maximal operator $M_{\sigma, r}$, defined by
\begin{equation}\label{eqn:mf}
	M_{\sigma,r}f(y)\coloneqq \sup_{0<t<r}\fint_{B(y,t)\cap\partial\Omega}f\,d\sigma,
\end{equation}
for any nonnegative measurable $f$. 
In the case where $k=k^{X_0}$ is the Poisson kernel, we get the following corollary of Theorem~\ref{thm:dahlberg}.
\begin{cor}\label{corollary:max_func_p_bd}
	Let $\Omega$ and $X_0$ be as in Theorem~\ref{thm:dahlberg}. Set $16r=R(1+\tau^2)^{-1/2}$, and recall the definition of $M_{\sigma, r}$ in~\eqref{eqn:mf}. Then, there are $C>1$ and $1<p<\infty$, both depending only on $\tau$ and $n$, such that 
	\begin{equation}\label{eqn:cor:mf}
		\int_{B(x,r)\cap\partial\Omega}\left|M_{\sigma, r}f\right|^p\,d\omega^{X_0}\le C \int_{B(x,2r)}|f|^p\,d\omega^{X_0},
	\end{equation}
	for any measurable nonnegative $f$.
\end{cor} 

\begin{prop}\label{prop:main_with_sign}
	Let $\tau_{1,1}$ be as in Lemma~\ref{lem:almost_monotonicity} and $a>0$.
	Assume that $\Omega$ and $u$ satisfy \eqref{cond:small_lip} and \eqref{cond:u_dirichlet} with $\tau < \tau_{1,1}$, and assume in addition that $u$ is normalized so that
	\begin{align*}
		\sup_{B(x,R)} \abs{u} \le 1.
	\end{align*}
	Then if $Q$ is a standard cube centered on $\partial \Omega$ so that $\ell(Q) \ge aR$, $u$ does not change sign in $Q \cap \Omega$, and there is a Borel subset $F \subset Q \cap \partial \Omega$ for which 
	\begin{align*}
		\sigma( F \cap Q) \ge \gamma \sigma (Q\cap\partial\Omega) \text{ and } \abs{\partial_\nu u } \le \epsilon/R \text{ on } F,
	\end{align*}
	then it follows that 
	\begin{align*}
		\sup_{B(x,R/2)} \abs{u} \le C \epsilon^\alpha,
	\end{align*}
	with $C > 1$ and $\alpha \in (0,1)$ depending just on $a$, $\tau$, $n$, and $\gamma$, but neither on $R$ nor on $\epsilon$. 
\end{prop}
\begin{proof}
	It is not restrictive to assume that $u\ge 0$ in $Q\cap\Omega$. Let $X_0$ be as in Theorem~\ref{thm:dahlberg}, and let $G(X_0,\cdot)$ be the Green's function of $\Omega$ with pole at $X_0$.
	
	Let $M>1$ be a constant to be chosen momentarily. By a covering argument, and using that the surface measure of a ball of radius $\rho$ is proportional to $\rho^{n-1}$, it is straightforward to see  that there exists $M_0$ that depends only on $n$, $\tau$, and $\gamma$, such that, for $M\ge M_0$,   there is a ball $B$ of radius $\ell(Q)/M^2$, centered in $(1-M^{-1/2})Q\cap\partial\Omega$, with  
	\begin{equation}\label{eqn:ball:signed}
		\sigma(F\cap B)\ge \gamma M^{-1}\sigma (B\cap\partial\Omega).
	\end{equation}
	Notice that, since $MB\subset Q$, $u\ge 0$ on $MB$. We also note that there exists a constant $M_1>1$, depending only on $\tau$ and $n$, such that there is a Lipschitz subdomain $D$ of $\Omega\cap B(x,R)$ with $B\cap\Omega\subset D\subset M_1B\cap\Omega$. Set $M=\max(M_0, M_1)$. We may now apply the boundary Harnack principle in $B$, comparing $u$ to the Green's function $G(X_0,\cdot)$. Therefore, if $X_B\in B\cap\Omega$ is such that $B(X_B,\ell(Q)(2M)^{-2}(1+\tau^2)^{-1})\subset B\cap\Omega$, we have
	\begin{equation}\label{eqn:signed:1}
		u(X)\approx G(X_0,X)\frac{u(X_B)}{G(X_0, X_B)}, \quad X\in B,
	\end{equation}
	where the implicit constants depend only on $\tau$ and $n$.
	For $\sigma$-almost every $z\in B\cap\partial\Omega$, we obtain $-\partial_\nu u(z)$ as a limit of the form $\lim_{Y\to z}u(Y)/|Y-z|$, where $Y$ varies along a fixed nontangential direction inside $\Omega$ (see, e.g., \cite[Appendix A]{Tolsa23} for a proof). By~\eqref{eqn:signed:1}, and using Theorem~\ref{thm:dahlberg}-(a), we get
	\begin{equation}\label{eqn:signed:2}
		-\partial_\nu u(z)\approx -\partial_{\nu}G(X_0,z)\, \frac{u(X_B)}{G(X_0, X_B)}= \frac{d\omega^{X_0}}{d\sigma}(z)\,\frac{u(X_B)}{G(X_0, X_B)}, 
	\end{equation}
	for $\sigma$-a.e. $z\in B\cap\partial\Omega$.
	Therefore, we may apply~\eqref{eqn:cor:mf} in $B$ with $-\partial_\nu u\,d\sigma=|\partial_\nu u|\,d\sigma$ in place of $d\omega^{X_0}$, $f=\chi_{_{F\cap B}}$, and $r=2\ell(Q)/M^2=\textup{diam}(B)$. In particular, there exists $1<p<\infty$ such that
	\begin{align*}
		\int_{B\cap\partial\Omega}\left|M_{\sigma, r}\chi_{_{F\cap B}}\right|^p|\partial_\nu u|\,d\sigma \le C_0\int_{F\cap B}|\partial_\nu u|\,d\sigma.
	\end{align*}
	Using that $|\partial_\nu u|\le\epsilon/R$ in $F$, and that, by~\eqref{eqn:ball:signed}, 
	\[
	M_{\sigma, r}\chi_{_{F\cap B}}(z)\ge \frac{\sigma(F\cap B)}{\sigma(B\cap\partial\Omega)}\ge \gamma M^{-1},\quad z\in B\cap\partial\Omega,
	\]
	we obtain 
	\begin{align}\label{eqn:maxl_cons}
		\fint_{B\cap\partial\Omega}|\partial_\nu u|\,d\sigma\leq \frac{C_0\, M^p}{\gamma^p}\, \fint_{F\cap B}|\partial_\nu u|\, d\sigma \leq  \frac{C_0\, M^p}{\gamma^p}\, \frac{\epsilon}{R}.
	\end{align}
	By~\eqref{eqn:rh} and~\eqref{eqn:signed:2}, $|\partial_\nu u|$ satisfies an $L^2$-reverse Hölder inequality, yielding 
	\[
	\left(\fint_{B\cap\partial\Omega}|\partial_\nu u|^2\,d\sigma\right)^{1/2}\le C'\frac{\epsilon}{R},
	\]
	where $C'$ depends only on $\tau$, $n$, and $\gamma$.
	Since we obtained smallness of the $L^2$-norm of $\partial_\nu u$ in a surface ball, we may now apply Lemma~\ref{lem:cu}, which gives, together with Moser's local boundedness estimate for harmonic functions and with the assumption $\sup_{B(x,R/2)} |u|\le 1$,
	\[
		\sup_{\frac{1}{8}B\cap\Omega} u\le K r^{-\frac{n}{2}}\|u\|_{L^2(\frac{1}{6}B\cap\Omega)}\le K' \epsilon^\theta,
    \]
	where $K'$ depends only on $\tau$, $n$, $a$, and $\gamma$.

        The extension of the estimate above to $B(x, R/2)$ follows now by standard techniques, so we just outline the main steps. First, remark that using the above estimate for $\abs{u}$ in $\tfrac{1}{8}B \cap \Omega$, we may use the three-ball inequality \cite[Lemma 5]{LMNN} to conclude that for all $y \in  \tfrac{1}{16} B \cap \partial \Omega $, we have that 
        \begin{align*}
            \fint_{B(y, \ell(Q)/(8M^2)) \cap \Omega  } u^2 \le C \epsilon^{\theta'}.
        \end{align*}
        Notice that the radius $\ell(Q)/(8M^2)$ is the same as the radius of $\tfrac{1}{8}B$. 
        We repeat this process of translating the balls (finitely many times), and apply Moser boundedness of harmonic functions at the boundary to conclude that 
        \begin{align*}
            \sup_{ B(x,3R/4) \cap \Omega \cap  \{ \dist(y, \partial \Omega) < c R \}   } \abs{u(y)} \le C \epsilon^\alpha 
        \end{align*}
        for some $c, \alpha \in (0,1)$ small depending on all of our parameters, $\tau$, $n$, $a$ and $\gamma$. Now that $u$ is quantitatively small near a thick neighborhood of $\partial \Omega$, we may use ``usual'' propagation of smallness, \cite[Theorem 2.1]{LM-notes} in the interior to conclude that 
        \begin{align*}
        \sup_{ B(x,R/2) \cap \Omega } \abs{u} \le C \epsilon^{\alpha'}
        \end{align*}
        for some $C >0$ and another small exponent $\alpha' \in (0,1)$, completing the proof of the Proposition.

\end{proof}
Using Proposition \ref{prop:main_with_sign} and Corollary \ref{cor:main_tool}, we can prove our main Theorem. It is straight-forward to see that Theorem \ref{thm:main_intro} follows from the Theorem below, using the three-ball inequalities of \cite{LMNN} and the same interior propagation as in the proof of the previous proposition.

\begin{thm}[Propagation of smallness]\label{thm:main}
	There exists some $\tau_0=\tau_0(n) \in (0,1)$ so that the following holds. 
	Let $a>0$.
	Assume that $\Omega$ and $u$ satisfy \eqref{cond:small_lip} and \eqref{cond:u_dirichlet} with $\tau < \tau_0$, and assume that $u$ is normalized so that 
	\begin{align*}
		\sup_{B(x,R)} \abs{u} \le 1.
	\end{align*}
	Assume that $Q$ is a standard cube centered on $\partial \Omega$  so that $\ell(Q) \ge aR$, and there is a Borel subset $F \subset Q \cap \partial \Omega$ and some $\gamma \in (0,1)$ for which
	\begin{align*}
		\sigma(F \cap Q) \ge \gamma \sigma(Q), \text{ and } \abs{\partial_\nu u } \le \epsilon/R \text{ on } F.
	\end{align*}
	Then it follows that 
	\begin{align*}
		\sup_{B(x,R/4)} \abs{u} \le  C \epsilon^\alpha  
	\end{align*}
	with $C>1$ and $\alpha\in(0,1)$ depending just on
$a$, $n$, and $\gamma$, but neither on $R$ nor on $\epsilon$.
\end{thm}
\begin{proof}
	Let $\epsilon \in (0,1)$ and, without loss of generality, we may assume $\epsilon \ll 1$. Our main goal is to find a ball $B(y,r)$ of radius $r \gtrsim_{a} R$ and center $y \in \partial \Omega \cap B(x, R/2)$ for which $\fint_{B(y,r)} u^2$ is small in terms of $\epsilon$:
	\begin{align}\label{eqn:goal}
		\fint_{B(y,r)} u^2 \le C \epsilon^\alpha  
	\end{align}
	for some $C \ge 1$ and $\alpha  \in (0,1)$ depending on $\gamma$. Once \eqref{eqn:goal} is achieved, one may conclude using the three-ball inequality of \cite{LMNN}, Moser boundedness of solutions, and interior propagation of smallness as in the proof of Proposition \ref{prop:main_with_sign}. We omit repeating those steps, and just prove \eqref{eqn:goal}.
	
	To this end, first, let us choose $k \ge 3$, $K(k) \ge 1$, and $\tau_0(k) \in (0,1)$ so that Corollary \ref{cor:main_tool} holds with these choice of parameters. We have also not yet determined the choice of $A$ in the definition of $N_u^*$, so let us set $A \coloneqq 16\sqrt{n}$ continue our proof. By definition of $N_u^*(Q)$, choose some $x_0 \in Q \cap \partial \Omega$ and $a R\le\, A \ell(Q) \le r \le 2 A \ell(Q)$ for which 
	\begin{align*}
		N_u^*(Q) = N_u(x_0, r) = \frac{1}{(2 \log 2)} \log \dfrac{ \fint_{B(x_0, 2r)} u^2     }{ \fint_{ B(x_0, r) }  u^2  }
	\end{align*}
	If it is the case that $N_u^*(Q) > \log(1/\epsilon)$, then we have by definition that 
	\begin{align*}
		\fint_{  B(x_0,r)  } u^2 \le e^{ - (2 \log 2) \log(1/\epsilon)  }\fint_{ B(x_0, 2r)  } u^2  \le \epsilon^{\beta }
	\end{align*}
	for some $\beta \in (0,1)$, by the normalization of $u$, and so we have found our ball $B(y,r) = B(x_0, r)$ in \eqref{eqn:goal}.
	
	Hence, we may instead assume the more challenging case, when $N^* \coloneqq N_u^*(Q) \le \log(1/\epsilon)$. Applying Corollary \ref{cor:main_tool}, we can find a sequence of $\ell \le K \log(N^*) + K \log(1/\gamma)$ cubes,
	\begin{align*}
		Q = q_0 \supset q_1 \supset q_2 \supset \cdots \supset q_\ell, \; \; q_i \in \mathcal{D}_k^{\partial \Omega}(q_{i-1}),
	\end{align*}
	so that 
	\begin{enumerate}[(i)]
		\item $\sigma( F \cap q_\ell  )  \ge ( \gamma/4) \sigma(q_\ell) $,
		\item\label{property:prop_2_them38} $\sum_{h=0}^\ell N_u^*(q_h)  \le M N^* \text{ for } 0 \le i \le \ell$,
		\item $u$ has no zeros in $\Omega \cap q_\ell$,
	\end{enumerate}
	where $M > 1$ depends on $\gamma$. If we denote by $x_q$ the center of $q_\ell$, then we apply Proposition \ref{prop:main_with_sign} on the scale of $q_\ell$ to conclude that 
	\begin{align}
		\fint_{ B(x_q,  2^{-\ell k}r  )  } u^2 \le C \epsilon^{2\alpha}
	\end{align}
	with $C >1$ and $\alpha \in (0,1)$ depending only on $\gamma$. 
	
	Next, by  Lemma \ref{lem:N*_comp} (taking $\tau_0$  smaller if necessary),
	\begin{align*}
		N_u^*(Q) =N_u(x_0, r) \le 4N_u(x_q, 2r),
	\end{align*}
    with the choice of $A$ aas above we have $|x_0-x_q|\le\sqrt{n}\ell(Q)\le A\ell(Q)/16\le r/2$, so that we can apply the Lemma~\ref{lem:N*_comp} at scale $r$
	while the fact that $x_q \in q_i \cap \partial \Omega$ for each $i$, the second inequality in Lemma \ref{lem:almost_monotonicity}, and the property \ref{property:prop_2_them38} show that 
	\begin{align*}
		\sum_{j = 0}^{\ell k }N_u(x_q,   2^{-j}r ) \le 2^{k+2} \sum_{h=0}^\ell N_u^*(q_h) \le 2^{k+2}M N_u^*(Q).
	\end{align*}
	Hence, by Definitions \ref{def:N} and \ref{def:N_*}, this allows us to estimate
	\begin{equation}\label{eqn:key_ineq}
		\begin{split}
		 \frac{ \fint_{ B(x_q, 4r)  } u^2  }{ \fint_{ B(x_q, 2r)  } u^2  }  = e^{(2 \log 2) N_u(x_q, 2r)} &     \ge e^{((\log 2)/2) N_u^*(Q)} \\
		 & \ge \left( e^{(\sum_{j=1}^{\ell k} (2 \log 2) N_u(x_q, 2^{-j}r) )} \right)^{1 /(2^{k+4}M) } \\
		 &  = \left( \frac{\fint_{  B(x_q, r)  } u^2  }{\fint_{B(x_q, 2^{-\ell k} r)} u^2  }  \right)^{1 / (2^{k+4}M) }.
		 \end{split}
	\end{equation}
	Fix any $\alpha' \in (0, \alpha)$, say $\alpha' = \alpha/2$. If we know that 
	\begin{align*}
		\fint_{  B(x_q, r)  } u^2 \le \epsilon^{2\alpha'},
	\end{align*}
	then we have found our desired ball as in \eqref{eqn:goal}, so we may assume the reverse inequality holds. In particular, we rearrange \eqref{eqn:key_ineq} to find
	\begin{align*}
		\fint_{ B(x_q, 2r)  } u^2 \le C \left( \fint_{B(x_q, 4r)} u^2  \right) \epsilon^{ 2(\alpha - \alpha')/(2^{k+4}M)   }  \le C \epsilon^{\tilde{\alpha}},
	\end{align*}
	for some $\tilde{\alpha} \in (0,1)$ depending on $\gamma$. Hence we have found our desired ball for \eqref{eqn:goal}, which completes the proof. 
	
\end{proof}

\section{Examples regarding the dimension}\label{sec:eg}
In this section, we show that the dimension $(n-1)$ is the correct one in Theorem \ref{thm:main_intro}. Namely, one may wonder if it is possible to prove a version of the main theorem for lower dimensional subsets where $\partial_\nu u $ is small. The first issue is one of regularity; in a $C^1$ domain $\Omega$, $\partial_\nu u$ can be made sense of just as an \textit{integrable} function on the boundary. However, we can still make a sense of ``$\partial_\nu u(x) = 0$'' at a point $x \in \partial \Omega$ provided that $u$ decays faster than linearly at $x$:
\begin{align}\label{eqn:bdry_vanish}
	\lim_{r \da 0} \frac{1}{r^{n+2}} \int_{B(x,r) \cap \Omega} u^2 \; dy = 0.
\end{align}
Adapting an example of Tolsa detailed in \cite[Section 9]{Gallegos}, we show that \eqref{eqn:bdry_vanish} may still happen (in $C^1$ domains) in a boundary subset of full dimension:
\begin{prop}\label{prop:eg}
	There exists a $C^1$ domain $\Omega \subset \R^2$, a non-negative, non-trivial harmonic function $u \ge 0$, and subset $E \subset \partial \Omega \cap B_1$ with $\dim_H E = 1$ satisfying 
	\begin{equation*}
		\begin{split}
			-\Delta u & = 0 \text{ in } B_2 \cap \Omega, \\
			u & = 0 \text{ on } B_2 \cap \partial \Omega,
		\end{split}	
	\end{equation*}
	so that for all $x \in E$,
	\begin{align*}
		\limsup_{r \da 0} \frac{1}{r^{2+2}} \int_{B(x,r) \cap \Omega} u^2 \; dy  = 0.
	\end{align*}
\end{prop}
\begin{proof}
   The domain $\Omega$ will be constructed in such a way that $E$ is a ``fat'' Cantor set of dimension $1$ contained in $\R \times \{0\} \subset \R^2$, and it is sketched in Figure \ref{fig:domain_Omega}.

    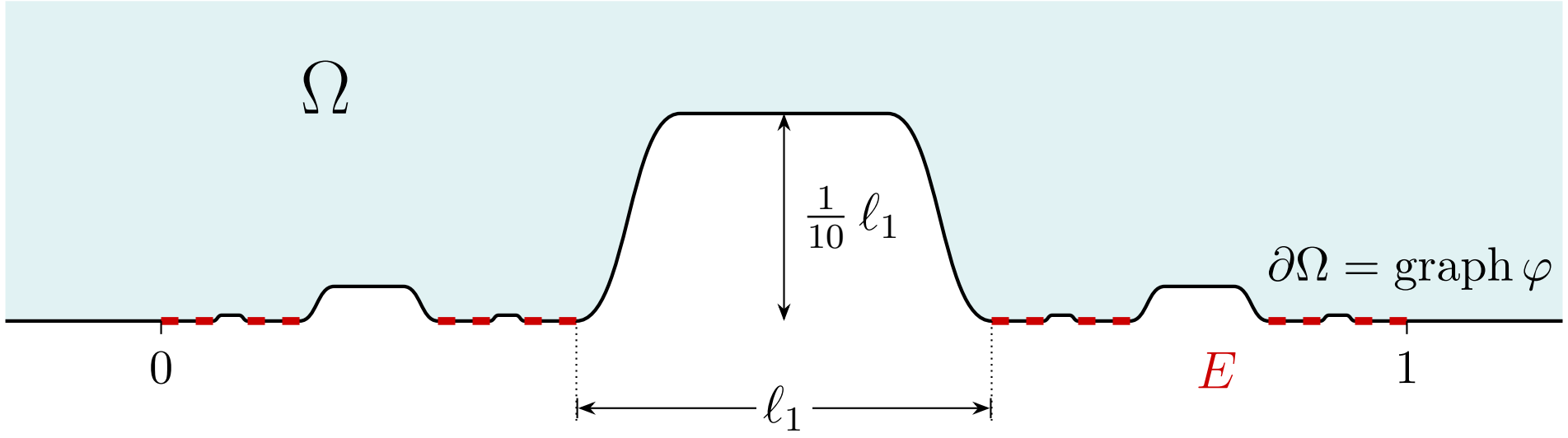
\begin{figure}[ht]
\centering
\def\boundary{(-9,0)
  foreach \x/\w/\h in {3/2/0.067, 8/8/0.4, 19/2/0.067, 24/24/2.4,
                       51/2/0.067, 56/8/0.4, 67/2/0.067}
  { -- (\x,0) .. controls +(\w/8,0) and +(-\w/8,0) .. ++(\w/4,\h)
    -- ++(\w/2,0) .. controls +(\w/8,0) and +(-\w/8,0) .. ++(\w/4,-\h) }
  -- (81,0)}
\begin{tikzpicture}[x=10cm/72, y=50cm/72, >={Stealth[length=4pt,width=3pt]}]
  \fill[TealBlue!12] \boundary -- (81,3.7) -- (-9,3.7) -- cycle;
  \draw[thick, line join=round] \boundary;
  \node[font=\Large] at (9.5,2.7) {$\Omega$};
  \node[above left, font=\small, inner sep=2pt] at (81,0.25)
    {$\partial\Omega=\operatorname{graph}\varphi$};

  \foreach \x in {0,2,5,7,16,18,21,23,48,50,53,55,64,66,69,71}
    \draw[red!80!black, line width=1.8pt] (\x,0) -- ++(1,0);
  \node[red!80!black, below] at ([yshift=-3pt]61,0) {$E$};
  \draw[thin] (0,0) -- ++(0,-3pt) node[below, font=\small] {$0$};
  \draw[thin] (72,0) -- ++(0,-3pt) node[below, font=\small] {$1$};

  \draw[densely dotted, thin] (24,0) -- ++(0,-8mm) (48,0) -- ++(0,-8mm);
  \draw[thin, |<->|] ([yshift=-7mm]24,0)
    -- node[fill=white, inner sep=1.5pt] {$\ell_1$} ([yshift=-7mm]48,0);
  \draw[thin, <->] (36,0) -- node[right] {$\tfrac{1}{10}\,\ell_1$} (36,2.4);
\end{tikzpicture}
\caption{The domain $\Omega=\{(x,y): y>\varphi(x)\}$ (not to scale) and the set $E\subset \partial \Omega.$}
\label{fig:domain_Omega}
\end{figure}
	
	Let us first construct the set $E \subset \R$. Consider the sequence of odd integers $k_j \in 2\N + 1 $ for $j \ge 1$ defined by
	\begin{align*}
		k_j = 
		\begin{cases}
			 3 & \text{ if $j$ is odd} \\
			j+1 & \text{ if $j$ is even} 
		\end{cases}
	\end{align*}
	along with the corresponding ``middle'' index between $1$ and $k_j$,
	\begin{align*}
		a_j = 
		\begin{cases}
			2 & \text{ if $j$ is odd} \\
			j/2+1 & \text{ if $j$ is even} 
		\end{cases}.
	\end{align*}
	We construct a typical modification of the middle-thirds Cantor set in the line inductively as follows. Set $E_0 = [0,1]$, split $E_0$ into $k_1 = 3$ equal intervals,
	\begin{align*}
		I^1_1 = [0,1/3], \;  I^1_2 = [1/3,2/3], \;  I^1_3 = [2/3,1], 
	\end{align*} 
	and denote by $E_1 = I_1^1 \cup I_3^1$. Inductively, assume for $j \in \N$ that $E_j$ has been constructed and is a union of $m_j = \prod_{i=1}^j (k_i-1)$ disjoint closed intervals
	\begin{align*}
		E_j = \bigcup_{\substack{ 1 \le n_i \le k_i \\ n_i \ne a_i }} I_{n_1 \cdots n_j}^j
	\end{align*}
	of equal length $\ell_j = (\prod_{i=1}^{j} k_i)^{-1}$. We construct $E_{j+1}$ as follows. Divide each such $I^j_{n_1 \cdots n_j}$ into $k_{j+1}$ intervals of equal length $\ell_{j}/k_{j+1} = \ell_{j+1}$, labeled $I^{j+1}_{n_1 \cdots n_j n_{j+1}}$, where the labels $1 \le n_{j+1} \le k_{j+1}$ correspond to the natural ordering of these intervals in $\R$. We then denote by $E_{j+1}$ the union of all such intervals, omitting the ``middle'' interval $I_{n_1 \cdots n_j a_{j+1}}$, i.e.,
	\begin{align*}
		E_{j+1} \coloneqq  \bigcup_{  \substack{1 \le n_i \le k_{i} \\  n_i \ne a_i } }		I^{j+1}_{n_1 \cdots n_{j+1}}.
	\end{align*}
	Notice that the set $E_j$ has the alternate description
	\begin{align}\label{eqn:E_j_complement}
		E_j =  [0,1] \setminus \Biggl( \bigcup_{p=1}^j \; \bigcup_{\substack{ 1 \le i \le p-1 \\ 1 \le n_i \le k_i \\  n_i \ne a_i   } } \mathrm{Int}( I_{n_1 \cdots n_{p-1} a_p }^p ) \Biggr).
	\end{align}
	
	The sets $E_{j+1} \subset E_j$ are nested compact sets, and so their intersection $E = \cap_{j \ge 1} E_j$ is also a compact subset of $[0,1]$. As is the case with the middle-thirds Cantor set, $E$ can be described by decimal expansions; recalling the definition of $\ell_j$, we have that 
	\begin{align*}
		E \equiv \Bigl \{ x = \sum_{j=1}^\infty (n_j-1) \ell_j \; : \;  1 \le n_j \le k_j, \; \; n_j \neq a_j \Bigr\}.
	\end{align*}
	Moreover, we see that $E$ satisfies $\dim_H E = 1$. This is a simple consequence of Frostman's lemma applied to the natural probability measure $\mu$ on $E$, which assigns 
	\begin{align*}
		\mu( I_{n_1\cdots n_j}^j  ) = \frac{1}{\prod_{i=1}^j (k_i-1)  }
	\end{align*}
	for each $j \ge 1$ and each choice of $1 \le n_i \le k_i$, $n_i \ne a_i$. Indeed, since $k_{2i} \ra \infty$ as $i \ra \infty$, we see that for any fixed $s \in (0,1)$,
	\begin{align*}
		\mu( I_{n_1 \cdots n_j}^j  ) = \frac{1}{\prod_{i=1}^j (k_i-1)  } \lesssim_s \frac{1 }{ (\prod_{i=1}^j k_i)^s  } = \ell_j^s
	\end{align*}
	independently of $j \ge 1 $, and so $\HD^s(E) > 0$ by Frostman's lemma.
	
	\vspace{0.5em}
		
	It remains to construct the domain $\Omega$, and prove our desired estimate \eqref{eqn:bdry_vanish} on the harmonic function $u$. First, we construct a $C^1$ function as follows. Fix a positive bump function, $\psi \in C^\infty_c([0,1])$ so that $0 \le \psi \le 1/10$, and so that $\psi(x) = 1/10$ for $x \in [1/4, 3/4]$. Recall from \eqref{eqn:E_j_complement} that if $x \in [0,1] \setminus E$, then for some $p \ge 1$, $x \in \mathrm{Int}( I^p_{n_1 \cdots n_{p-1} a_p}  )$ with each of the $1 \le n_i \le k_i$ satisfying $n_i \ne a_i$ for $1 \le i \le p-1$. Using this notation, we define the function $\phi \ge 0$ by 
	\begin{align*}
		\phi(x) = \begin{cases}
			0 & x \in E \cup [0,1]^c \\
			(\tfrac{\ell_p}{p}) \psi(\frac{x- \inf( I )}{\ell_p} ) & x \in I =  \mathrm{Int}(I_{n_1\dotsc n_{p-1} a_p}^p)
		\end{cases},
	\end{align*}
	and notice that $\phi \ge 0$ is a $C^1$ function vanishing on $E$. Indeed, wherever $\phi \neq 0$, $\phi$ is locally given by a smooth function. As for any point $x$ for which $\phi(x) = 0$, one readily checks that also $\phi'(x) =0$, and moreover that $\phi'$ is continuous. We omit the details of these computations, but note that the second statement that $\phi'$ is continuous follows from the fact that for $y \in \mathrm{Int}(I^p_{n_1 \cdots n_{p-1} a_p})$ near $x$, we have
	\begin{align*}
		\abs{\phi'(y)} \le  p^{-1} \norm{\psi'}_\infty \ra 0 \text{ as } p \ra \infty.
	\end{align*}
	With $\phi$ constructed, we simply denote $\Omega = \{ (x,y) \; : \; y > \phi(x)\}$ to be the region above the graph of $\phi$, so that $\Omega$ is indeed a $C^1$ domain.
	
	Finally, consider the bounded Jordan domain $\tilde{\Omega} \coloneqq \Omega \cap B(0,2)$, and define 
	\begin{align*}
		u(x) = \omega_{\tilde{\Omega}}( x, \partial B(0,2))
	\end{align*}
	to be the harmonic measure of $\partial B(0,2)$ in the domain $\tilde{\Omega}$ with at pole $x \in \tilde{\Omega}$. Since $\tilde{\Omega}$ is a bounded Lipschitz domain, we know that $u \ge 0 $ is harmonic and strictly positive in $\tilde{\Omega}$, and $u$ vanishes continuously on $\partial \Omega \cap B(0,2) \subset \partial \tilde{\Omega}$ (see for example, \cite{JK-bdry}). For each $x \in E$, and each $0 < r \ll 1$, consider the point $x_r = (x, r) \in \tilde{\Omega}$, and $x_0 = (x,0) \in E \times \{0\} \subset  \partial \tilde{\Omega} \cap \partial \Omega$. By \cite[Theorem 6.2]{GM}, we have the convenient, explicit estimate for harmonic measure
	\begin{align}\label{eqn:theta_bd}
		u(x_r) \le \frac{8}{\pi} \exp \biggl \{ - \pi \int_r^{1/2} \frac{dt}{t\Theta(t)}   \biggr \},
	\end{align}
	where $\Theta(t) \coloneqq \HD^1 \bigl(  \partial B(x_0, t) \cap \tilde{\Omega}  \bigr)/t$ is the re-normalized length of $\partial B(x_0, t)$ inside $\tilde{\Omega}$. By construction of $\Omega$ (namely, since $\phi \ge 0$), we have that $\Theta(t) \le \pi$ for all such $r < t < 1/2$. 
	
	On the other hand, for $r >0$ small, there are many scales $t$ for which $\Theta(t)$ is smaller. Indeed, let $j \in \N$ be any odd for which $r < \ell_j < 1/10 $, and choose indices so that $x \in I^j_{n_1 \cdots n_j}$ with each $n_i \ne a_i$. Since $\partial \Omega$ is defined with a positive ``bump'' of height $\ell_j/(10j)$ in the center of $I^j_{n_1 \cdots n_{j-1} a_j}$, we readily see that there is a scale $t_j \simeq \ell_j$ so that for every $t \in (t_j, (1+2/5)t_j)$, we have the strict inequality $0 < \Theta(t) \le \pi - c/j$ for some $c\in (0,1)$ fixed. Inverting, we then have for such $t$,
	\begin{align*}
		\frac{1}{t \Theta(t)} \ge \frac{1}{\pi} \left( \frac{1}{t(1 - c/(\pi j))} \right) = \frac{1}{ \pi} \left( \frac{1}{t} + \frac{c}{\pi j t (1 - c/(\pi j))}  \right) \ge \frac{1}{\pi} \left( \frac{1}{t} + \frac{c}{\pi j t }\right),
	\end{align*}
	and so since the scales $(t_j, (1+2/5)t_j)$ are disjoint, we obtain for all $r < t < 1/2$,
	\begin{align*}
		\frac{1}{t \Theta(t)} \ge \frac{1}{\pi t} + \frac{c}{\pi^2  t } \sum_{ \substack{ j \ge 3 \\ j \text{ odd}  } } \frac{1}{j }\, \chi_{(t_j, (1+2/5)t_j)}(t).
	\end{align*}
	Writing $j(r) \in 2\N+1$ for the largest odd integer $k$ for which $\ell_k > r$, we conclude
	\begin{align*}
		  \int_{r}^{1/2} \frac{dt}{t \Theta(t)}  & \ge \frac{1}{\pi} \log(1/(2r)) + \tilde{c} \sum_{\substack{3 \le j \le j(r) \\ j \text{ odd}}}  \int_{t_j}^{(1+2/5)t_j} \frac{dt}{jt} \\
		  & \ge \frac{1}{\pi} \log(1/(2r)) + \tilde{c} \,\log(7/5) \sum_{\substack{3 \le j \le j(r) \\ j \text{ odd}}} \frac{1}{j},
	\end{align*}
	for some $\tilde{c} \in (0,1)$ fixed. Combining this with \eqref{eqn:theta_bd}, we conclude that 
	\begin{align*}
		u(x_r) \le C r \exp \biggl \{ - \tilde{c}  \sum_{\substack{3 \le j \le j(r) \\ j \text{ odd} }}  \frac{1}{j} \biggr\},
	\end{align*}
	for a different $\tilde{c} \in (0,1)$. Since $x_r$ is a corkscrew point for the point $x_0 \in \partial \Omega$ at the scale $r$, we conclude using standard estimates for non-negative harmonic functions in Lipschitz domains (again, see \cite{JK-bdry}) that 
	\begin{align*}
		\frac{1}{r^{2+2}} \int_{B(x_0, r) \cap \Omega } u^2 \; dy \le C (u(x_r)/r)^2 \le C  \exp \biggl \{ - \tilde{c}  \sum_{\substack{3 \le j \le j(r) \\ j \text{ odd} }}  \frac{1}{j} \biggr \} \ra 0
	\end{align*}
	as $r \ra 0$, since $j(r) \ra \infty$ as $r \ra 0$. Since $x \in E$ was arbitrary, this completes the proof of the \eqref{eqn:bdry_vanish} and, hence, of the Proposition.
\end{proof}
Note that while $\dim_H E = 1$ in the above result, it is impossible to construct such an analogous $E \subset \partial \Omega$ and $u$ with $\HD^{1}(E) > 0$, since we know that $\partial_\nu u \; d\sigma$ is an $A_2$ weight with respect to $d\sigma = d\HD^1|_{\partial \Omega}$, by Dahlberg's theorem. Of course, indeed, the reason such an $E$ cannot be constructed can also be deduced from our main result, Theorem \ref{thm:main_intro}, which in turn uses Dahlberg's theorem.

\appendix

\section{The Kukavica-Nystr\"om frequency function}\label{sec:appendix}

Let $u \colon B_2 \subset \R^n \ra \R$ be a non-zero harmonic function and recall the Kukavica-Nystr\"om frequency function defined by 
\begin{align*}
	 N^{\mathrm{KN}}_u(r) \coloneqq \frac{r}{2} \dfrac{d}{dr} \log \left( r^{-n} H_u(0,r)\right), \; \; 0 < r < 2,
\end{align*}
for $H_u$ as in Definition \ref{def:N} with $\Omega = B_2$.

Since $u$ is harmonic, it can be written as a linear combination of homogeneous harmonic polynomials, $P_k(x)$, where $P_k$ are orthonormal on $\partial B_1 = \S^{n-1}$: 
\begin{align}\label{eqn:spherical_harmonics}
	u(x) = \sum_{k  \ge 0 } a_k P_k(x), \; \; \int_{\partial B_1} P_i P_j \; d\sigma = \delta_{ij},
\end{align}
where we use the standard notation for the surface measure on $\mathbb S^{n-1}$. In fact, the $P_k|_{\S^{n-1}}$ are spherical harmonics, $-\Delta_{\S^{n-1}} P_k = - k(k-n-2) P_k$, and given the expansion of $u$ above, we may write 
\begin{align*}
	h_u(0,r) \coloneqq r^{-n} H_u(0,r) = r^{-n} \int_{0}^{r} s^{n-1} \int_{\partial B_1} u(s \omega )^2 \; d\sigma(\omega) = \sum_{k \ge 0} \tfrac{a_k^2}{2k+n} r^{2k},
\end{align*}
so that 
\begin{align}\label{eqn:hhp}
	N_u^{\mathrm{KN}}(r) = \left ( \sum_{k \ge 1} \frac{k a_k^2}{2k+n} r^{2k} \right) \, \left (\sum_{ k \ge 0 }   \frac{a_k^2}{2k+n} r^{2k} \right)^{-1}. 
\end{align}
As in the case of the Almgren frequency function, we know that $N_u^{\mathrm{KN}}(r)$ is increasing and that $N_{u}^{\mathrm{KN}}(r)$ is constant on a nontrivial interval $I \subset(0,1)$ if and only if $u$ is homogeneous to some degree; the equality \eqref{eqn:hhp} shows that the relationship between this homogeneity and the constant $N_{u}^{\mathrm{KN}}(r)$ is then the same, justifying the appearance of the factor $\tfrac{1}{2}$ in the definition of $N_{u}^{\mathrm{KN}}(r)$:
\begin{align*}
	N_u^{\mathrm{KN}}(r) \equiv d  \; \; \text{ if and only if    $u$ is homogeneous of degree } d \in \N \cup \{0\}.
\end{align*}

The following result, which is used in the proof of Lemma \ref{lem:true_bdd}, is exactly as in the frequency dropping property \cite[Lemma 3.16]{NV17} but for the Kukavica-Nystr\"om frequency function, instead of the Almgren frequency. For the sake of completeness, we provide the details of the proof, following the arguments in the cited Lemma.
\begin{lemma}\label{lem:appendix}
	Let $u \not \equiv 0$ be harmonic in $B_R \subset \R^n$, and suppose that 
    \begin{equation}\label{eq:hp_lemma_a1}
        \min_{k \in \N} \abs{ N_u^{\mathrm{KN}}(r) -  k  } = \epsilon > 0,\;\text{ for some } 0 < r < R.
    \end{equation}
    Then 
	\begin{align}\label{eq:derivative_N_KV}
		 \dfrac{d}{dt} N_u^{\mathrm{KN}}|_{t=r} \ge 2 \epsilon(1-\epsilon)/r.
	\end{align}
	Thus if $\dist( N_{u}^{\mathrm{KN}}(r)  , \N) = 2 \epsilon > 0$, then $N_u^{\mathrm{KN}}(r) - N_u^{\mathrm{KN}}(r/e) \ge \epsilon$. 
\end{lemma}
\begin{proof}
	By scale invariance of $N_{u}^{\mathrm{KN}}$, we may assume $r = 1$ and that
	\begin{align*}
		h_u(0,1) = 	H_u(0,1) = \int_{B_1} u^2  \; dx = 1.
	\end{align*} 
	We choose $d \in \N \cup \{0 \}$ to be the integer part of $N_u^{\mathrm{KN}}(1)$, so that $d \le N_u^{\mathrm{KN}}(1)$, and moreover, by the hypothesis of the Lemma, $d \le N_u^{\mathrm{KN}}(1) - \epsilon$. To ease notation, we write $h(t) = h_u(0,t)$, and $N(t)=N_u^{\mathrm{KN}}(0,t)$.

	As in \eqref{eqn:spherical_harmonics}, we write $u$ as a linear combination of homogeneous harmonic polynomials:
	\begin{align*}
		u(x) = \sum_{k \ge 0} a_k P_k(x),
	\end{align*}
	so that $N_u^{\mathrm{KN}}(t)$ takes the form \eqref{eqn:hhp}. 
	It is useful to write $N_u^{\mathrm{KN}}(t) -d $ using the following splitting of frequencies larger (resp. smaller) than $d$:
	\begin{align*}
		h_+(t) & \coloneqq \sum_{k \ge d + 1} a_k^{2}t^{2k},  & h_-(t) & \coloneqq \sum_{0 \le k \le d-1} a_k^2 t^{2k}, \\
		N_+(t) & \coloneqq \frac{ \sum_{k \ge d+1} \frac{k a_k^2}{2k+n} t^{2k} }{ h_+(t) }, &  N_-(t) & \coloneqq \frac{ \sum_{1 \le k \le d-1} \frac{k a_k^2}{2k+n} t^{2k} }{ h_-(t) }, \\
		f_+(t) & \coloneqq  \frac{h_+(t)}{t^{2d+2}} \left(  N_+(t) -d   \right), & f_-(t) & \coloneqq  \frac{h_-(t)}{t^{2d+2}} \left( d -  N_-(t)   \right).
	\end{align*}
	With the notation above, notice that we may write 
	\begin{align*}
		N(t) & = \frac{ N_-(t) h_-(t) + \frac{d}{2d+n} a_d^2 t^{2d} + N_+(t)h_+(t) }{  h(t) }  \\
		& = \frac{ N_-(t) h_-(t) +  d (  h(t) - h_+(t) - h_-(t)   ) + N_+(t)h_+(t) }{  h(t) } \\
		& = - \frac{h_-(t)}{h(t)} \left(  d - N_-(t) \right) + \frac{h_+(t)}{h(t)} \left( N_+(t) - d \right) + d,
	\end{align*}
	so that rearranging and applying the definition of $f_{\pm}$ then gives us 
	\begin{align}
		N(t) -d = \frac{t^{2d+2}}{h(t)} \left(   f_+(t) - f_-(t) \right).
	\end{align}
	
	Recalling the definition of $N(t)$ as the logarithmic derivative, we can write
	\begin{align*}
		\frac{h(t)}{t^{2d+2}} = h(1) \exp \left( -2 \int_t^1 \frac{N(s) - d - 1 }{s}  \; ds\right).
	\end{align*}
	Also, notice that we can compute explicitly, 
	\begin{align*}
		\dfrac{d}{dt} f_+(t) = 2 \sum_{k \ge d+1} \frac{(k-d-1)(k-d)}{2k+n}\, a_k^2 t^{2(k-d-1)-1} \ge 0,\\
		\dfrac{d}{dt} f_-(t) = 2 \sum_{0 \le k \le d-1} \frac{(k-d-1)(d-k)}{2k+n}\, a_k^2 t^{2(k-d-1)-1} \le 0,
	\end{align*}
	from which we conclude that 
	\begin{align*}
		0 & \le \dfrac{d}{dt} \left( (N(t) - d) \exp \left( -2 \int_t^1 \frac{N(s)-d-1}{s} \; ds   \right)  \right) \\
		& = \exp \left( -2 \int_t^1 \frac{N(s)-d-1}{s} \; ds  \right) \left(   N'(t) + 2 (N(t) - d) \frac{N(t) -d - 1}{t} \right).
	\end{align*}
	Hence, this implies that 
	\begin{align*}
		N'(t) \ge \frac{2(N(t)-d) ( d+1 - N(t)   )  }{t}.
	\end{align*}
	As long as $N(t) \in (d, d+1)$, the right-hand side above is positive, and \eqref{eq:derivative_N_KV} follows by the assumption \eqref{eq:hp_lemma_a1}. Finally, we note that the second claim in the statement follows easily from the inequality above by integration. 
\end{proof}

\bibliographystyle{alpha}
\bibliography{bibl}

\begin{thebibliography}{AEWZ14}

\bibitem[AE97]{AE97}
Vilhelm Adolfsson and Luis Escauriaza.
\newblock {$C^{1,\alpha}$} domains and unique continuation at the boundary.
\newblock {\em Comm. Pure Appl. Math.}, 50(10):935--969, 1997.

\bibitem[AEK95]{AEK95}
Vilhelm Adolfsson, Luis Escauriaza, and Carlos~E. Kenig.
\newblock Convex domains and unique continuation at the boundary.
\newblock {\em Rev. Mat. Iberoamericana}, 11(3):513--525, 1995.

\bibitem[AEWZ14]{AEWZ}
Jone Apraiz, Luis Escauriaza, Gengsheng Wang, and Can Zhang.
\newblock Observability inequalities and measurable sets.
\newblock {\em J. Eur. Math. Soc. (JEMS)}, 16(11):2433--2475, 2014.

\bibitem[BW90]{BW90}
Jean Bourgain and Thomas~H. Wolff.
\newblock A remark on gradients of harmonic functions in dimension {$\geq 3$}.
\newblock {\em Colloq. Math.}, 60/61(1):253--260, 1990.

\bibitem[Car39]{C39}
Torsten Carleman.
\newblock Sur un probl\`eme d'unicit\'e{} pur les syst\`emes d'\'equations aux
  d\'eriv\'ees partielles \`a{} deux variables ind\'ependantes.
\newblock {\em Ark. Mat. Astr. Fys.}, 26(17):9, 1939.

\bibitem[Dah77]{Dah77}
Bj{\"o}rn E.~J. Dahlberg.
\newblock Estimates of harmonic measure.
\newblock {\em Arch. Rational Mech. Anal.}, 65(3):275--288, 1977.

\bibitem[FG25]{FG-preprint}
Benjamin Foster and Josep Gallegos.
\newblock Propagation of smallness near codimension two for gradients of
  harmonic functions, 2025.

\bibitem[Gal23]{Gallegos}
Josep~M. Gallegos.
\newblock Size of the zero set of solutions of elliptic {PDE}s near the
  boundary of {L}ipschitz domains with small {L}ipschitz constant.
\newblock {\em Calc. Var. Partial Differential Equations}, 62(4):Paper No. 113,
  52, 2023.

\bibitem[GL86]{GL86}
Nicola Garofalo and Fang-Hua Lin.
\newblock Monotonicity properties of variational integrals, {$A_p$} weights and
  unique continuation.
\newblock {\em Indiana Univ. Math. J.}, 35(2):245--268, 1986.

\bibitem[GM05]{GM}
John~B. Garnett and Donald~E. Marshall.
\newblock {\em Harmonic measure}, volume~2 of {\em New Mathematical
  Monographs}.
\newblock Cambridge University Press, Cambridge, 2005.

\bibitem[Jez]{Jeznach-preprint}
Cole Jeznach.
\newblock Propagation of smallness for the gradient of solutions to elliptic
  pdes.
\newblock In preparation.

\bibitem[JK82a]{JK-bdry}
David~S. Jerison and Carlos~E. Kenig.
\newblock Boundary behavior of harmonic functions in nontangentially accessible
  domains.
\newblock {\em Adv. in Math.}, 46(1):80--147, 1982.

\bibitem[JK82b]{JK82}
David~S. Jerison and Carlos~E. Kenig.
\newblock The logarithm of the {P}oisson kernel of a {$C\sp{1}$}\ domain has
  vanishing mean oscillation.
\newblock {\em Trans. Amer. Math. Soc.}, 273(2):781--794, 1982.

\bibitem[JK85]{JK85}
David~S. Jerison and Carlos~E. Kenig.
\newblock Unique continuation and absence of positive eigenvalues for
  {S}chr\"odinger operators.
\newblock {\em Ann. of Math. (2)}, 121(3):463--494, 1985.
\newblock With an appendix by E. M. Stein.

\bibitem[KT01]{KT01}
Herbert Koch and Daniel Tataru.
\newblock Carleman estimates and unique continuation for second-order elliptic
  equations with nonsmooth coefficients.
\newblock {\em Comm. Pure Appl. Math.}, 54(3):339--360, 2001.

\bibitem[KZ22]{KZ22}
Carlos~E. Kenig and Zihui Zhao.
\newblock Boundary unique continuation on {$C^1$}-{D}ini domains and the size
  of the singular set.
\newblock {\em Arch. Ration. Mech. Anal.}, 245(1):1--88, 2022.

\bibitem[KZ26]{KZ26}
Carlos~E. Kenig and Zihui Zhao.
\newblock Interior and boundary unique continuation.
\newblock {\em Matematica}, 5(2):9, 2026.
\newblock Id/No 34.

\bibitem[LM18]{LM-notes}
Alexander Logunov and Eugenia Malinnikova.
\newblock Quantitative propagation of smallness for solutions of elliptic
  equations.
\newblock In {\em Proceedings of the {I}nternational {C}ongress of
  {M}athematicians---{R}io de {J}aneiro 2018. {V}ol. {III}. {I}nvited
  lectures}, pages 2391--2411. World Sci. Publ., Hackensack, NJ, 2018.

\bibitem[LM20]{LM-notes2}
Alexander Logunov and Eugenia Malinnikova.
\newblock Lecture notes on quantitative unique continuation for solutions of
  second order elliptic equations.
\newblock In {\em Harmonic analysis and applications}, volume~27 of {\em
  IAS/Park City Math. Ser.}, pages 1--33. Amer. Math. Soc., [Providence], RI,
  [2020] \copyright 2020.

\bibitem[LMNN21]{LMNN}
Alexander Logunov, Eugenia Malinnikova, Nikolai Nadirashvili, and Fedor
  Nazarov.
\newblock The sharp upper bound for the area of the nodal sets of {D}irichlet
  {L}aplace eigenfunctions.
\newblock {\em Geom. Funct. Anal.}, 31(5):1219--1244, 2021.

\bibitem[McC23]{Mccurdy23}
Sean McCurdy.
\newblock Unique continuation on convex domains.
\newblock {\em Rev. Mat. Iberoam.}, 39(1):1--28, 2023.

\bibitem[Muc72]{Muc72}
Benjamin Muckenhoupt.
\newblock Weighted norm inequalities for the {Hardy} maximal function.
\newblock {\em Trans. Amer. Math. Soc.}, 165:207--226, 1972.

\bibitem[Muc74]{Muc74}
Benjamin Muckenhoupt.
\newblock The equivalence of two conditions for weight functions.
\newblock {\em Studia Math.}, 49(2):101--106, 1974.

\bibitem[MV12]{MV12}
Eugenia Malinnikova and Sergio Vessella.
\newblock Quantitative uniqueness for elliptic equations with singular lower
  order terms.
\newblock {\em Math. Ann.}, 353(4):1157--1181, 2012.

\bibitem[Nad79]{Nad79}
Nikolai~S. Nadirashvili.
\newblock Estimating solutions of elliptic equations with analytic coefficients
  bounded on some set.
\newblock {\em Mosc. Univ. Math. Bull.}, 34(2):44--48, 1979.

\bibitem[NV17]{NV17}
Aaron Naber and Daniele Valtorta.
\newblock Volume estimates on the critical sets of solutions to elliptic
  {PDE}s.
\newblock {\em Comm. Pure Appl. Math.}, 70(10):1835--1897, 2017.

\bibitem[PT26]{PT26}
Mart{\'i} Prats and Xavier Tolsa.
\newblock Harmonic measure in {Euclidean} spaces, 2026.
\newblock Book manuscript.

\bibitem[Tol23]{Tolsa23}
Xavier Tolsa.
\newblock Unique continuation at the boundary for harmonic functions in {$C^1$}
  domains and {L}ipschitz domains with small constant.
\newblock {\em Comm. Pure Appl. Math.}, 76(2):305--336, 2023.

\bibitem[Wol92]{Wolff92}
Thomas~H. Wolff.
\newblock A property of measures in {${\bf R}^N$} and an application to unique
  continuation.
\newblock {\em Geom. Funct. Anal.}, 2(2):225--284, 1992.

\end{thebibliography}

\end{document}